\documentclass[11pt,reqno]{amsart}
\usepackage[margin=1.15in]{geometry}
\usepackage{amsmath,amssymb,amsthm,enumitem,mathtools,booktabs}
\usepackage{microtype}
\usepackage{tikz-cd}
\usepackage{hyperref}

\newtheorem{theorem}{Theorem}[section]
\newtheorem{proposition}[theorem]{Proposition}
\newtheorem{lemma}[theorem]{Lemma}
\newtheorem{corollary}[theorem]{Corollary}

\theoremstyle{definition}
\newtheorem{definition}[theorem]{Definition}
\newtheorem{example}[theorem]{Example}
\newtheorem{question}[theorem]{Question}

\newtheorem{remark}[theorem]{Remark}
\numberwithin{equation}{section}

\newcommand{\K}{\mathbb{K}}

\newcommand{\fa}{\mathfrak{a}}

\newcommand{\q}{\mathfrak{q}}
\newcommand{\p}{\mathfrak{p}}
\newcommand{\m}{\mathfrak{m}}
\newcommand{\cC}{\mathcal{C}}
\newcommand{\cD}{\mathcal{D}}

\DeclareMathOperator{\Ass}{Ass}
\DeclareMathOperator{\Min}{Min}
\DeclareMathOperator{\height}{ht}

\DeclareMathOperator{\depth}{depth}

\DeclareMathOperator{\comp}{comp}
\DeclareMathOperator{\Sym}{Sym}

\begin{document}
 
\title[Symbolic powers of binomial edge ideals via $d$-sequences]{Symbolic powers of binomial edge ideals via $d$-sequences}

\author{Marie Amalore Nambi}
\address{Sabanci University, Faculty of Engineering and Natural Sciences, Orta Mahalle, Tuzla, 34956,
Istanbul, Turkey}
\email{amalore.p@gmail.com, amalore.pushparaj@sabanciuniv.edu}

\author{S Selvaraja}
\address{Department of Mathematics, Indian Institute of Technology Bhubaneswar,
Bhubaneswar 752050, India}
\email{selvas@iitbbs.ac.in}

\subjclass[2020]{Primary 13F65, 13A30, 13H10; Secondary 05E40, 13A15, 13C70}
\keywords{Binomial edge ideal, symbolic power, $d$-sequence, almost complete intersection,
associated primes of powers, linear type, resurgence, net-free graph, edge ideal}

\begin{abstract}
Let $J_G$ be the binomial edge ideal of a finite simple graph $G$. We study the question of when the symbolic powers of $J_G$ coincide with its ordinary powers and, more generally, the containment problem $J_G^{(s)}\subseteq J_G^r$. Our first tool is a general description of the associated primes of the powers of an ideal generated by a $d$-sequence in terms of finitely many explicit colon ideals. For almost complete intersections in Cohen--Macaulay rings we determine the asymptotic set of associated primes and show that, in the Gorenstein case, it is already attained by the second power. To apply this to binomial edge ideals we classify all graphs whose edge binomials form a $d$-sequence in some order, answering a question of Amalore Nambi and Kumar: besides the known trees and unicyclic graphs, exactly one family of bicyclic graphs occurs, and $J_G$ is of linear type for all of them. We then prove that symbolic and ordinary powers of $J_G$ agree, with constant depth, for all $d$-sequence forests and cycles of length at least four. For graphs that become a disjoint union of paths after deleting one edge, we establish equality of these powers and a lower bound for their depth. These results settle a conjecture of Jayanthan, Kumar and Sarkar. Finally we show that, locally at suitable primes, a binomial edge ideal is the sum of a complete intersection and a monomial edge ideal. This transfers the theory of symbolic powers of edge ideals to binomial edge ideals: it yields lower bounds for the resurgence of $J_G$ and shows that the whisker graph of an odd cycle of length $2k+1\ge5$ is net-free but has $J_G^{(s)}\ne J_G^s$ for all $s\ge k+1$, which answers a question of Ene, Rinaldo and Terai in the negative. For the whisker graph of the $5$-cycle one has $J_G^{(2)}=J_G^2$ but $J_G^{(3)}\ne J_G^3$, so the equality of the second powers does not propagate to higher powers in general.
\end{abstract}

\maketitle

\section{Introduction}\label{sec:intro}

Let $G$ be a finite simple graph on the vertex set $[n]=\{1,\dots,n\}$, let $\K$ be a field, and let $S=\K[x_1,\ldots,x_n,y_1,\ldots,y_n]$ be the polynomial ring in $2n$ variables over $\K$. To each edge $e=\{i,j\}\in E(G)$ with $i<j$ one associates the \emph{edge binomial} $f_e=f_{ij}=x_iy_j-x_jy_i$, which is the $2$-minor on the columns $i$ and $j$ of the generic $2\times n$ matrix with rows $(x_1,\dots,x_n)$ and $(y_1,\dots,y_n)$. The \emph{binomial edge ideal} of $G$ is
\[
J_G=(f_{ij}: i<j,\ \{i,j\}\in E(G))\subseteq S.
\]
These ideals were introduced by Herzog, Hibi, Hreinsd\'ottir, Kahle and Rauh~\cite{HHHKR} and independently by Ohtani~\cite{O}; they interpolate between the ideal of adjacent $2$-minors (paths),  the ideal of corner $2$-minors (star graphs) and the ideal of all $2$-minors (complete graphs), and their algebraic properties have been studied intensively in terms of the combinatorics of $G$. 
Given an ideal $I$ in a Noetherian ring $R$, its $s$-th \emph{symbolic power} is $I^{(s)}=\bigcap_{\p\in\Min(I)}(I^sR_\p\cap R)$, the intersection of the primary components of $I^s$ belonging to the minimal primes of $I$. Thus $I^{(s)}\supseteq I^s$, with equality if and only if $I^s$ has no embedded associated primes. The ideal $J_G$ is radical, and its minimal primes are the prime ideals $P_T(G)$ indexed by the cut sets $T$ of $G$ \cite[Corollary~2.2 and Theorem~3.2]{HHHKR}; moreover $J_G^{(s)}=\bigcap_T P_T(G)^s$, where $T$ ranges over the cut sets of $G$ \cite{EH}; see Section \ref{sec:prelim} for the precise definitions. The central question of this paper is for which graphs $G$ the powers of $J_G$ are given by this formula, that is,
\begin{equation}\label{eq:question}
J_G^s=\bigcap_{T}P_T(G)^s~\text{for all } s\ge1 ,
\end{equation}
and, when \eqref{eq:question} fails, how far apart the two kinds of powers are.

The equality $J_G^{(s)}=J_G^s$ for all $s\geq 1$ has been  established for several classes of graphs, including closed  graphs~\cite{EH}, complete multipartite graphs~\cite{Oh2},  caterpillar trees, net-free generalized caterpillar graphs, graphs with $|\Ass(J_G)|=2$~\cite{JBR}, pendant clique graphs~\cite{JBR2}, and Cohen--Macaulay net-free block graphs~\cite{ERT}. These classes, and the ones obtained below, may be combined: the graphs for which the two kinds of powers agree are closed under induced subgraphs and under disjoint unions (Lemma \ref{lem:induced} and Proposition \ref{prop:components}).

A \emph{net} is a triangle with a pendant edge at each vertex, and Ene, Rinaldo and Terai \cite[Question 5.6]{ERT} asked whether $J_G^{(s)}=J_G^s$ for all $s$ holds for every graph without an induced net; they verified for all graphs with at most $8$ vertices that $J_G^{(2)}=J_G^2$ is equivalent to net-freeness, and they observed that in general $J_G^{(s)}=J_G^s$ for all $s$ implies $J_G^{(2)}=J_G^2$, which implies $J_G^{(s)}=J_G^s$ for some $s\ge2$, which implies that $G$ is net-free. The principal tool in \cite{EH,ERT,JBR} is the passage to a squarefree initial ideal, which requires good control of a Gr\"obner basis of $J_G$ and is not available, for instance, for cycles of length at least $4$.

Our approach is different and is based on the structure of the generating sequence of $J_G$, through the notion of $d$-sequence introduced by Huneke~\cite{Hu1,Hu2}. A sequence $a_1,\ldots,a_m$ in a Noetherian ring $R$ is a \emph{$d$-sequence} if it minimally generates the ideal $I=(a_1,\ldots,a_m)$ and satisfies $(\q_k:a_ka_l)=(\q_k:a_l)$ for all $1\leq k\leq l\leq m$, where $\q_k=(a_1,\ldots,a_{k-1})$. Regular sequences are $d$-sequences, and ideals generated by $d$-sequences are of linear type, that is,  their Rees algebra is the symmetric algebra \cite{C1985,Hu1,V}. For a simpler proof of the linear type assertion, see \cite{R91}. Put $U_k=(\q_k:a_k)$, and write $\mu(\,\cdot\,)$ for the minimal number of generators of an ideal of a local ring. Our first result is general and is the engine of the paper.

\begin{theorem}[Theorems \ref{thm:powers} and \ref{thm:aci}]\label{thmP}
Let $a_1,\dots,a_m$ be a $d$-sequence generating an ideal $I$ of a Noetherian ring $R$.
\begin{enumerate}
\item For all $n\ge1$,
\[
\Ass(R/I^n)\subseteq\Ass(R/I)\cup\bigcup_{k=1}^m\Ass\bigl(R/(I+U_k)\bigr).
\]
If $R$ is local, or a standard graded algebra over a field and the $a_k$ are homogeneous,
then the depth of $R/I^n$ is bounded below by the least depth of the rings $R/I$ and
$R/(I+U_k)$. If $\p\in\Ass(R/I^n)\setminus\Ass(R/I)$, then $IR_\p$ is not generated by a
regular sequence. Conversely, every prime $\p\supseteq I$ with $\mu(IR_\p)=\height\p$ is
associated to some power of $I$.
\item Suppose that $R$ is Cohen--Macaulay, $I$ is radical, $m\ge2$, and the elements
$a_1,\dots,a_{m-1}$ form a regular sequence. Let $\mathcal A(I)$ be the set of all primes
$\p\supseteq I$ of height $m$ which are not minimal over $I$ and at which $I$ is not a
complete intersection. Then the sets $\Ass(R/I^n)$ increase with $n$,
\[
\Ass(R/I^n)=\Min(I)\cup\mathcal A(I)~\text{for } n\gg0 ,
\]
and if $R$ is Gorenstein this equality holds for all $n\ge2$. In particular
$I^{(n)}=I^n$ for all $n$ if and only if $\mathcal A(I)=\emptyset$, and for Gorenstein $R$
this is equivalent to $I^{(2)}=I^2$.
\end{enumerate}
\end{theorem}

The first part of (1) is a variant of Raghavan's filtration of $R/I^n$ for ideals
generated by quadratic sequences \cite[Theorem 5.4]{Ra}; see also \cite{JKS2}. What matters for us is that the right-hand side does not depend on $n$ and consists of finitely many explicit ideals. Part (2) is the main general result. For unmixed almost complete intersections in Gorenstein local rings, statements of this kind go back to Brodmann \cite{Br}. For unmixed ideals of analytic deviation one, the equivalence in Theorem~3.8(4) also follows from Huckaba and Huneke \cite[Theorem~2.5]{HH92}. Here neither unmixedness nor the Cohen--Macaulay property of $R/I$ is assumed, and both fail for the binomial edge ideals of cycles; what replaces them is the observation that the possible embedded primes have height exactly $m$, so that the rings $(R/I)_\p$ are one-dimensional and reduced, hence Cohen--Macaulay. At such a prime, a result of Brodmann on the depth of the conormal module shows that, in the Gorenstein case, $I/I^2$ has nonzero torsion after localization at $\mathfrak p$ whenever $IR_{\mathfrak p}$ needs $m$ generators (Lemma~\ref{lem:linkage}). In the Cohen--Macaulay case the same primes are detected asymptotically by Burch's inequality, since $IR_\p$ is of linear type and hence of maximal analytic spread.

To apply Theorem \ref{thmP} to binomial edge ideals one has to know when the edge
binomials form a $d$-sequence. The trees and the unicyclic graphs with this
property were determined in \cite{JKS1,JKS2,ANK1,ANK2}, and \cite[Question 5.1]{ANK1} asks for a classification of all such graphs.
Since the ideals generated by edge binomials are radical, the $d$-sequence property is
equivalent to a condition on minimal primes (Proposition \ref{cor:radical}), and hence to
a purely combinatorial condition on cut sets (Theorem \ref{thm:criterion}). To state the
answer, let $\cD$ be the class of connected graphs $G$ which have a vertex $v$ such that every
branch at $v$ is a path, all branches except at most one are simple, and the exceptional
branch, if present, is of type I, II or III; see Definition \ref{def.types}.

\begin{theorem}[Theorems \ref{thm:components} and \ref{thm:classification}, Corollary
\ref{cor:lineartype}]\label{thmC}
The edge binomials of a graph $G$ form a $d$-sequence in some order if and only if at most
one connected component of $G$ is not a path and that component belongs to $\cD$. For
these graphs $J_G$ is of linear type.
\end{theorem}

Thus a connected graph with this property is a tree, a unicyclic graph, or a cycle with
one chord and pendant paths attached at one end of the chord; no connected graph of cycle
rank at least $3$ occurs. For trees and unicyclic graphs the classification is due to
\cite{ANK1,ANK2}, as is the reduction to connected graphs \cite[Lemma 2.3]{ANK2}; Theorem
\ref{thmC} answers \cite[Question 5.1]{ANK1}. The graphs with two cycles and the linear
type of their binomial edge ideals are new. The proof does not proceed by cycle rank.
Instead we determine exactly which edges can be added, in a $d$-sequence, to a disjoint
union of paths (Theorem \ref{thm:firststep}); this first non-regular step already forces
the shape of the whole graph.

For the graphs in Theorem~\ref{thmC}, Theorem~\ref{thmP}(1) reduces the study of the powers of $J_G$ to that of the ideals $J_G+U_k$. The key observation is that these ideals are again binomial edge ideals whenever the $k$-th edge joins two distinct connected components of the graph formed by the preceding edges (Lemma \ref{lem:colon}; see \cite[Theorem~3.7]{M14}). For forests, every step is of this form, and the resulting graphs are block graphs. A local analysis at their cut sets (Lemma~\ref{lem:local}) then yields a complete answer.

\begin{theorem}[Theorem \ref{thm:forest}]\label{thmF}
Let $G$ be a forest on $[n]$ with $c$ connected components whose edge binomials form a
$d$-sequence in some order; that is, all components of $G$ are paths except possibly one,
which has at most two vertices of degree at least $3$, and if there are two, they are
adjacent and one of them has degree $3$. Then for all $s\ge1$
\begin{gather*}
\Ass(S/J_G^s)=\Min(J_G),~ J_G^{(s)}=J_G^s=\bigcap_{T\in\cC(G)}P_T(G)^s,\\
\depth S/J_G^s=n+c .
\end{gather*}
\end{theorem}

For graphs with cycles the last edges of a $d$-sequence join two vertices of the same
component, and the colon ideals are no longer binomial edge ideals. In the almost
complete intersection case Theorem \ref{thmP}(2) applies instead.

\begin{theorem}[Theorem \ref{thm:Fe}, Corollaries \ref{cor:cyclepowers} and
\ref{cor:aci}]\label{thmQ}
Let $G$ be a graph on $[n]$.
\begin{enumerate}
\item If $G-e$ is a disjoint union of paths for some edge $e$, then $J_G$ is a complete
intersection at every non-minimal prime of height $|E(G)|$. Consequently
$\Ass(S/J_G^s)=\Min(J_G)$ and $J_G^{(s)}=J_G^s=\bigcap_{T\in\cC(G)}P_T(G)^s$ for all
$s\ge1$. If $G$ is a cycle of length $n\ge4$, then moreover $\depth S/J_G^s=n$ for all $s$.
\item If $J_G$ is an almost complete intersection, then $J_G^{(2)}=J_G^2$ if and only if
$J_G^{(s)}=J_G^s$ for all $s$, if and only if $G$ is net-free, if and only if $G-e$ is a
disjoint union of paths for some edge $e$.
\end{enumerate}
\end{theorem}

The graphs in $(1)$ are, apart from paths, a cycle with pendant paths attached at the two
ends of one of its edges, or two paths joined by an edge between any two of their
vertices, together with further paths (Lemma \ref{lem:Fefamily}). In particular, part (1) settles \cite[Conjecture 4.17(b)]{JKS1}, which asserts that the symbolic Rees algebra of $J_{C_n}$ coincides with its Rees algebra.
For a triangle with pendant paths the equality in $(1)$ follows from \cite{EH}, since
such a graph is closed; the cycles of length at least $4$, with or without pendant paths,
are new. For these graphs $J_G$ is not unmixed and $S/J_G$ is not Cohen--Macaulay, so the
criteria for unmixed almost complete intersections do not apply. The key step is the
local analysis of Lemma \ref{lem:keylocal}. Part $(2)$ shows that for almost complete
intersections net-freeness is the right criterion; the implication from the equality of
powers to net-freeness rests on
the fact that an induced net excludes $J_G^{(s)}=J_G^s$ for every $s\ge2$, which follows from
\cite[Theorem 4.1]{ERT}, applied to the net itself, together with the behaviour of both
kinds of powers under passing to induced subgraphs (Lemma \ref{lem:induced} and
Corollary \ref{cor:net}); Section \ref{sec:monomial} gives a second proof of this fact
which is independent of \cite{ERT}. For the
regularity of the powers of $J_G$ for $d$-sequence graphs see \cite{ANK1,ANK2,JKS2,SZ2023}.

In general, however, net-freeness is not sufficient, and this is the last main result of
the paper. It concerns all graphs and the \emph{containment problem}: for which $s$ and
$r$ is $J_G^{(s)}\subseteq J_G^r$? By \cite{ELS,HH} one has $I^{(hr)}\subseteq I^r$ for
every radical ideal $I$ of big height $h$ in a regular ring containing a field, and the
\emph{resurgence} $\rho(I)=\sup\{s/r : I^{(s)}\not\subseteq I^r\}$ introduced in
\cite{BoH} measures the optimal slope. For binomial edge ideals of weakly closed graphs
the quotient $S/J_G$ is $F$-pure in positive characteristic \cite{Ma}, which yields the
containment $J_G^{(hr-h+1)}\subseteq J_G^r$ of Harbourne's conjecture; see \cite{GH}. That route
has a limited reach: it was shown in \cite{LM} that $S/J_G$ fails to be
$F$-pure in every positive characteristic as soon as $G$ contains an asteroidal triple, and
that in characteristic $2$ the $F$-pure binomial edge ideals are precisely those of weakly
closed graphs. The graphs used below to violate $J_G^{(s)}=J_G^s$ are of the first kind
(Remark \ref{rem:monomial}(e)), so $F$-purity, and likewise the symbolic $F$-splitting
of \cite{RM}, is not available for them. The only asymptotic
invariant of the symbolic powers of $J_G$ computed so far is the Waldschmidt constant
$\widehat\alpha(J_G)=\lim_s\alpha(J_G^{(s)})/s$, together with the asymptotic regularity
\cite{BLRT}, and it gives no information on the resurgence: the least degree of an element of
$J_G^{(s)}$ is $2s$ for every graph, because $J_G^{(s)}$ is contained in the $s$-th power
of the minimal prime $P_\emptyset(G)$, a sum of ideals of $2$-minors in disjoint sets of
variables (see \cite[Theorem 3.4]{BLRT}), so that $\widehat\alpha(J_G)=\alpha(J_G)=2$ and the
standard bound $\rho(I)\ge\alpha(I)/\widehat\alpha(I)$ of \cite{BoH} is trivial. Thus degree arguments do not separate $J_G^{(s)}$ from $J_G^s$, and, to the best of our knowledge, no lower bound for the resurgence of a binomial edge ideal is known.  

Our approach to the containment problem is a structure theorem: at suitable primes, a
binomial edge ideal is, up to a regular sequence of parameters, a \emph{monomial} edge
ideal. We call a set $W$ of vertices of $G$ \emph{anchored} if every $w\in W$ has a neighbour
outside $W$ and all neighbours of $w$ outside $W$ lie in one connected component $C_w$ of
$G-W$. Let $H_W$ be the graph on $W$ whose edges are the edges $\{w,w'\}$ of $G$ with
$C_w\ne C_{w'}$, the \emph{contact graph} of $W$, let $I(H_W)\subseteq \K[X_w : w\in W]$ be its monomial edge ideal, and let
$P_W(G)$ be the prime ideal generated by the variables $x_w,y_w$, $w\in W$, and by the
$2$-minors $f_{ij}$ with $i,j$ in the same component of $G-W$.

\begin{theorem}[Theorems \ref{thm:monomial} and \ref{thm:containment}, Corollary
\ref{cor:whisker}]\label{thmE}
Let $W$ be an anchored set of vertices of a graph $G$, and $P=P_W(G)$.
\begin{enumerate}
\item The ideal $J_GS_P$ is generated by a regular sequence, which is part of a regular
system of parameters of $S_P$, and by the monomials $x_wx_{w'}$, $\{w,w'\}\in E(H_W)$,
where the $x_w$ belong to a complementary part of that system of parameters.
\item If $I(H_W)^{(s)}\not\subseteq I(H_W)^r$, then $J_G^{(s)}\not\subseteq J_G^r$. In
particular $\rho(J_G)\ge\rho(I(H_W))$.
\item If $H_W$ contains an odd cycle of length $2k+1$, then $J_G^{(s)}\ne J_G^s$ for all
$s\ge k+1$.
\item Let $H^*$ be the graph obtained from a graph $H$ by attaching a pendant edge at
each vertex. Then $V(H)$ is anchored in $H^*$ with $H_{V(H)}=H$. Hence, if $H$ is a cycle
of length $2k+1\ge5$, then $H^*$ is net-free but $J_{H^*}^{(s)}\ne J_{H^*}^s$ for all
$s\ge k+1$; and if $H=K_m$, $m\ge3$, then $\rho(J_{H^*})\ge2(m-1)/m$.
\end{enumerate}
\end{theorem}

Part (1) is the structure theorem: locally at the prime $P_W(G)$ of an anchored set, $J_G$
is the sum of a complete intersection and of the monomial edge ideal of the contact graph
$H_W$, in independent parameters. Parts (2)--(4) are its consequences: every
non-containment $I(H_W)^{(s)}\not\subseteq I(H_W)^r$ between symbolic and ordinary powers of
the edge ideal of a contact graph is inherited by $J_G$, so that a substantial part of the
theory of symbolic powers of edge ideals of graphs transfers to binomial edge ideals.
For $k=1$ part (3) recovers the obstruction given by the net, by an argument independent
of \cite{ERT}; for $k\ge2$ it gives a negative answer to \cite[Question 5.6]{ERT}: a
$5$-cycle with a pendant edge at each vertex has $10$ vertices and no triangle, and its
binomial edge ideal has $J_G^{(3)}\ne J_G^3$. A computation shows that for this graph
$J_G^{(2)}=J_G^2$ (Remark \ref{rem:monomial}(b)). So neither of the implications
``net-free $\Rightarrow J_G^{(s)}=J_G^s$ for all $s$'' and
``$J_G^{(2)}=J_G^2\Rightarrow J_G^{(s)}=J_G^s$ for all $s$'' of \cite[Question 5.6]{ERT} holds in general,
whereas the question whether $J_G^{(2)}=J_G^2$ is equivalent to net-freeness remains open. By part (4), there is no constant $c<2$ such
that $J_G^{(s)}\subseteq J_G^r$ for all graphs $G$ and all $s\ge cr$, although for each fixed
$G$ such a constant exists by \cite{ELS,HH}.

Conversely, if the components $C_w$, $w\in W$, of an anchored set $W$ are pairwise
distinct, then $G$ contains the whisker graph $H_W^*$ of the contact graph as an
induced subgraph (Proposition \ref{prop:clique}). The resurgence of $J_G$ is therefore
bounded below, for an arbitrary graph $G$, by $2\tau/m$, where $m$ is the number of
vertices and $\tau$ the vertex cover number of such an induced subgraph of a contact graph (Corollary
\ref{cor:resurgence}); for a triangle this is the net and the bound $4/3$.

Proposition \ref{prop:contactforest} shows, conversely, that a graph with at most two
vertices of degree at least $3$ has only forests as contact graphs; by Corollary
\ref{cor:noobstruction} this covers all the graphs of Theorems \ref{thmC}, \ref{thmF}
and \ref{thmQ}, so that Theorem \ref{thmE} is consistent with them.

\medskip\noindent\textit{Organization of the paper.} Section \ref{sec:prelim} collects the necessary background. Section \ref{sec:powers} proves Theorem \ref{thmP}, Section \ref{sec:bei} proves Theorem \ref{thmC}, Section \ref{sec:lcbei} proves Theorems \ref{thmF} and \ref{thmQ}, and Section \ref{sec:monomial} proves Theorem \ref{thmE} and discusses its consequences for the containment problem.

\medskip\noindent\textit{Conventions.} Throughout, rings are commutative and Noetherian, graphs are finite and simple, and $\K$ is an arbitrary field. For a graph $G$ we write $V(G)$ and $E(G)$ for its vertex and edge sets, $N_G(v)$ for the set of neighbours of a vertex $v$, $\deg_G(v)=|N_G(v)|$, and $G-T$ for the induced subgraph on $V(G)\setminus T$. All other notation is introduced in Section \ref{sec:prelim}.

\section{Preliminaries}\label{sec:prelim}

In this section we collect the notation, definitions and known results used in the paper. Throughout,  $\K$ is a field, and $S$ denotes the polynomial ring $\K[x_1,\dots,x_n,y_1,\dots,y_n]$.

 Let $R$ be a Noetherian ring. For an ideal $\fa$ of a local ring, $\mu(\fa)$ denotes its minimal
number of generators. We use the following standard notions; see \cite{BH,Mat} for details.
 For a finitely generated $R$-module $M$, $\Ass(M)$ denotes its set of associated primes, and $\Min(I)$ the set of minimal primes of $I$. An ideal $I$ is \emph{radical} if it is the intersection of its minimal primes; then $\Ass(R/I)=\Min(I)$. The $s$-th \emph{symbolic power} of $I$ is $I^{(s)}=\bigcap_{\p\in\Min(I)}(I^sR_\p\cap R)$. Since $I^{(s)}$ is the intersection of the primary components of $I^s$ belonging to the minimal primes of $I$, one has $I^{(s)}=I^s$ if and only if $\Ass(R/I^s)=\Min(I)$. Symbolic powers commute with localization: $I^{(s)}R_\p=(IR_\p)^{(s)}$ for every prime $\p\supseteq I$.

For a local ring $R$ (or a standard graded algebra over a field, with homogeneous ideals), $\depth M$ is the length of a maximal $M$-regular sequence in the maximal (homogeneous) ideal. We shall use the \emph{depth lemma}: for a short exact sequence $0\to M'\to M\to M''\to0$ of finitely generated modules one has $\depth M\ge\min\{\depth M',\depth M''\}$ and $\depth M'\ge\min\{\depth M,\depth M''+1\}$. Moreover $\depth M\le\dim R/\p$ for every $\p\in\Ass(M)$, and if $x$ is an $M$-regular element in the maximal ideal, then $\depth M/xM=\depth M-1$.
  An ideal $I$ of a local ring is a \emph{complete intersection} if it is generated by a regular sequence; in a Cohen--Macaulay local ring this is the case if and only if $\mu(I)=\height I$. If $IR_\p$ is a complete intersection, then the modules $I^jR_\p/I^{j+1}R_\p$ are free over $R_\p/IR_\p$. An ideal $I$ of $R$ is \emph{generically a complete intersection} if $IR_\p$ is a complete intersection for every $\p\in\Min(I)$. Following \cite{JKS1}, we call $I$ an \emph{almost complete intersection} if $\mu(I)=\height I+1$ and $I$ is generically a complete intersection.

 The \emph{Rees algebra} of $I$ is $\mathcal R(I)=\bigoplus_{n\ge0}I^nt^n\subseteq R[t]$; it is a quotient of the symmetric algebra $\Sym(I)$, and $I$ is of \emph{linear type} if $\Sym(I)\to\mathcal R(I)$ is an isomorphism. Both constructions commute with localization. For a local ring $(R,\m)$ the \emph{fiber cone} of $I$ is $\mathcal R(I)/\m\mathcal R(I)$, and its Krull dimension $\ell(I)$ is the \emph{analytic spread} of $I$; one always has $\ell(I)\le\dim R$. Burch's inequality \cite{Bu} states that, for a local ring $R$,
\begin{equation}\label{eq:burch}
\ell(I)\le\dim R-\inf_{n\ge1}\depth R/I^n .
\end{equation}

Let $a_1,\dots,a_m$ be a sequence of elements of $R$, and put $\q_k=(a_1,\dots,a_{k-1})$ for $1\le k\le m$ (so $\q_1=0$) and $I=(a_1,\dots,a_m)$; this notation is used throughout the paper. The following notion is due to Huneke. Here, as in \cite{Hu1,Hu2}, a sequence $a_1,\dots,a_m$ \emph{minimally generates} $I$ if no $a_k$ lies in the ideal generated by the remaining elements; the ring is not assumed to be local.

\begin{definition}[\cite{Hu1,Hu2}] \label{def:dseq}
The sequence $a_1,\dots,a_m$ is a \emph{$d$-sequence} if it minimally generates $I$ and
\[
(\q_k:a_ka_l)=(\q_k:a_l)~\text{for all } 1\le k\le l\le m .
\]
\end{definition}

If $e_1,\dots,e_m$ is an ordering of the edges of a graph $G$ such that the edge binomials $f_{e_1},\dots,f_{e_m}$ form a $d$-sequence, we call it a \emph{$d$-ordering} of $G$; this is the sense in which we say that the edge binomials of $G$ form a $d$-sequence in some order.
Every regular sequence is a $d$-sequence. An ideal generated by a $d$-sequence is of linear type \cite[Theorem 3]{C1985}; see also \cite[Theorem 3.1]{Hu1}. We shall use the following theorem of Huneke \cite[Theorem 2.1]{Hu2}: if $a_1,\dots,a_m$ is a $d$-sequence, then
\begin{equation}\label{eq:huneke}
(\q_k:a_k)\cap I^n=\q_kI^{n-1}~\text{for all } n\ge1 \text{ and } 1\le k\le m .
\end{equation}

\begin{lemma}\label{lem:dseq}
Assume that $a_1,\dots,a_m$ minimally generate $I$. Then $a_1,\dots,a_m$ is a $d$-sequence
if and only if $(\q_k:a_k)\cap I=\q_k$ for every $k$. In this case $(\q_k:a_k)=(\q_k:I)$
for every $k$.
\end{lemma}

\begin{proof}
The first assertion is well known, see \cite[Theorem 2]{C1985}: the implication ``only if'' is the case $n=1$ of \eqref{eq:huneke}, and for the converse note that $za_ka_l\in\q_k$ with $k\le l$ gives $za_l\in(\q_k:a_k)\cap I=\q_k$.
For the second assertion, $I(\q_k:a_k)\subseteq(\q_k:a_k)\cap I=\q_k$, so $(\q_k:a_k)\subseteq(\q_k:I)$, and the other inclusion is trivial.
\end{proof}

Throughout, all graphs are finite and simple, and isolated vertices are allowed. Unless otherwise specified, their vertex set is $[n]=\{1,\ldots,n\}$. Let $G$ be a finite simple graph and $T\subseteq V(G)$. The induced subgraph of $G$ on $T$, denoted by $G[T]$,  is the graph with vertex set $T$ and edge set $E(G[T])=\{\{u,v\}\in E(G):u,v\in T\}$.
For $T\subseteq[n]$, $G-T$ is the induced subgraph on $V(G)\setminus T$, $c_G(T)$ is the number of its connected components, and $\comp(G-T)$ is the partition of $V(G)\setminus T$ into their vertex sets. For $a,b\notin T$ we write $a\sim b$ in $G-T$ if $a$ and $b$ lie in the same component of $G-T$.

A \emph{linear forest} is a graph whose connected components are paths, with isolated vertices regarded as paths of length zero. A vertex $v$ of a linear forest $F$ is called \emph{interior} if $\deg_F(v)=2$.
A vertex $t$ is a \emph{cut vertex} of $G$ if $G-t$ has more components than $G$. Following \cite{HHHKR}, a subset $T\subseteq[n]$ has the \emph{cut point property} if every $t\in T$ is a cut vertex of $G-(T\setminus\{t\})$. We denote by $\cC(G)$ the family of subsets with this property and call its members the \emph{cut sets} of $G$.

For $T\subseteq[n]$, let $G_1,\ldots,G_c$ be the connected components of $G-T$, where $c=c_G(T)$, and let $\widetilde G_i$ denote the complete graph on $V(G_i)$. Define
\[
P_T(G)
=
(x_t,y_t:t\in T)
+
\sum_{i=1}^{c}J_{\widetilde G_i}.
\]
More generally, for $W\subseteq[n]$ and a partition $\beta$ of $[n]\setminus W$ into non-empty blocks we put
\begin{equation}\label{eq:PWbeta}
P(W,\beta)=(x_w,y_w : w\in W)+\sum_{B\in\beta}J_{\widetilde {B}},
\end{equation}
where $\widetilde {B}$ is the complete graph on $B$; thus $P_T(G)=P(T,\comp(G-T))$. For an arbitrary $W\subseteq[n]$, not necessarily a cut set, we write $P_W(G)=P(W,\comp(G-W))$; it is a prime ideal containing $J_G$. For any two vertices $i,j$ we also write $f_{ij}=x_iy_j-x_jy_i$ when $i>j$, so that $f_{ji}=-f_{ij}$. Since $S/P(W,\beta)$ is a tensor product over $\K$ of coordinate rings of generic $2\times|B|$ matrices of rank at most one, $P(W,\beta)$ is a prime ideal of height $2|W|+\sum_{B\in\beta}(|B|-1)=n+|W|-|\beta|$; see \cite[Lemma 3.1]{HHHKR}, whose proof applies verbatim. For $W=T$ and $\beta=\comp(G-T)$ this is the height formula of Theorem \ref{thm:HHHKR}(2) below.

The following theorem describes the prime decomposition of $J_G$.

\begin{theorem}\label{thm:HHHKR}
For every graph $G$ on $[n]$:
\begin{enumerate}
\item \cite[Corollary~2.2]{HHHKR} $J_G$ is a radical ideal;
\item \cite[Lemma~3.1 and Theorem~3.2]{HHHKR} each $P_T(G)$ is a prime ideal of height $|T|+n-c_G(T)$, and
$J_G=\bigcap_{T\subseteq[n]}P_T(G)$;
\item \cite[Corollary 3.9]{HHHKR} the minimal primes of $J_G$ are exactly the $P_T(G)$ with $T\in\cC(G)$.
\end{enumerate}
\end{theorem}

Part~(3) is stated in \cite{HHHKR} for connected graphs. The general case follows, since $J_G$ is the sum of the ideals $J_{G_i}$ of the components $G_i$ of $G$, in disjoint sets of variables: the minimal primes of $J_G$ are the sums $\sum_iP_{T_i}(G_i)=P_{T_1\cup\dots\cup T_c}(G)$ of minimal primes of the $J_{G_i}$, and $T\in\cC(G)$ if and only if $T\cap V(G_i)\in\cC(G_i)$ for all $i$. Since the component of $t$ in $G-(T\setminus\{t\})$ consists of
$t$ and of the components of $G-T$ containing a neighbour of $t$, we have
\begin{equation}\label{eq:cutset}
\begin{aligned}
T\in\cC(G)
\quad\Longleftrightarrow\quad&
\bigl|\{C\in\comp(G-T):N_G(t)\cap C\neq\emptyset\}\bigr|
\geq 2\\
&\text{for every }t\in T.
\end{aligned}
\end{equation}
In particular, no cut set contains a vertex of degree at most one.

\begin{proposition} \label{lem:membership}
Let $W\subseteq[n]$, let $\beta$ be a partition of $[n]\setminus W$, and let $H$ and $G$ be graphs on $[n]$.
\begin{enumerate}
\item For $i\ne j$, $f_{ij}\in P(W,\beta)$ if and only if $i\in W$, or $j\in W$, or $i$ and $j$ lie in the same block of $\beta$. In particular, for $T\subseteq[n]$, $f_{ij}\in P_T(G)$ if and only if $i\in T$, or $j\in T$, or $i\sim j$ in $G-T$.
\item For $u\in[n]$, $x_u\in P(W,\beta)$ if and only if $u\in W$; likewise for $y_u$.
\item If $H$ is a subgraph of $G$ and $T\subseteq[n]$, then $J_G\subseteq P_T(H)$ if and only if
$\comp(H-T)=\comp(G-T)$.
\end{enumerate}
\end{proposition}

For $P_T(G)$ these facts are well known and used throughout the literature; see for instance \cite[Section 3]{M14}. The proof is the same for $P(W,\beta)$.

\begin{proof}
(1) If one of the conditions holds, then $f_{ij}\in P(W,\beta)$ by definition.
Conversely let $i,j\notin W$ lie in different blocks $B,B'$ of $\beta$. At the
point with $(x_u,y_u)=(1,0)$ for $u\in B$, $(x_u,y_u)=(0,1)$ for $u\in B'$ and
$(x_u,y_u)=(0,0)$ otherwise, all generators of $P(W,\beta)$ vanish, but $f_{ij}$ takes
the value $\pm1$.

(2) Modulo the variables $x_w,y_w$, $w\in W$, the ideal $P(W,\beta)$ is generated in degree $2$ and therefore contains no variable.

(3) By (1), $J_G\subseteq P_T(H)$ if and only if every edge of $G-T$ joins two vertices in the same component of $H-T$. As $\comp(H-T)$ refines $\comp(G-T)$, this holds exactly when the two partitions agree.
\end{proof}

 A \emph{block graph} is a connected graph each of whose blocks (maximal $2$-connected subgraphs, including bridges) is a complete graph; we also call a graph a block graph if each of its connected components is one. For a connected block graph $G$ on $[n]$ one has $\depth S/J_G=n+1$ \cite[Theorem 1.1]{EHH}, and $S/J_G$ is Cohen--Macaulay if and only if every vertex of $G$ lies in at most two maximal cliques \cite[Theorem 1.1]{EHH}. A graph $G$ is \emph{closed} if its vertices can be labelled so that for all edges $\{i,j\}$ and $\{i,k\}$ with $i<j$, $i<k$ one has $\{j,k\}\in E(G)$, and for all edges $\{i,k\}$ and $\{j,k\}$ with $i<k$, $j<k$ one has $\{i,j\}\in E(G)$; equivalently, $J_G$ has a quadratic Gr\"obner basis with respect to the lexicographic order induced by this labelling \cite[Theorem 1.1]{HHHKR}. For closed graphs $J_G^{(s)}=J_G^s$ for all $s$ \cite[Corollary 3.4]{EH}. The \emph{net} is the graph on six vertices obtained from a triangle by attaching a pendant edge at each of its vertices; a graph is \emph{net-free} if it contains no net as an induced subgraph.

For the symbolic powers of $J_G$ we use the following description. For every $T\subseteq[n]$ the ring $S/P_T(G)$ is a tensor product of polynomial rings and of coordinate rings of generic $2\times k$ matrices of rank at most one, whose defining ideals of $2$-minors have symbolic powers equal to ordinary powers. Hence each prime $P_T(G)$ satisfies $P_T(G)^{(s)}=P_T(G)^s$ for all $s$ \cite[Section 2]{EH}, and therefore

\begin{equation}\label{eq:symbolicbei}
J_G^{(s)}=\bigcap_{T\in\cC(G)}P_T(G)^s~\text{for all } s\ge1 .
\end{equation}
The two kinds of powers behave well under passing to induced subgraphs and to disjoint unions.

\begin{lemma}\label{lem:induced}
Let $H$ be an induced subgraph of $G$, and let $S_H\subseteq S$ be the polynomial ring in
the variables of the vertices of $H$. Then $J_H^{(s)}=J_G^{(s)}\cap S_H$ and
$J_H^s=J_G^s\cap S_H$ for all $s$. Consequently, if $J_G^{(s)}=J_G^s$, then
$J_H^{(s)}=J_H^s$.
\end{lemma}

\begin{proof}
The first equality is \cite[Lemma 3.8]{BLRT}; for the convenience of the reader we
include the short argument. Since $P_T(G)\supseteq P_{T_0}(G)$ for some cut set $T_0\subseteq T$
whenever $T\subseteq[n]$, the intersection in \eqref{eq:symbolicbei} may be taken over all
$T\subseteq[n]$. Let $\pi\colon S\to S_H$ be the retraction which sends the variables of the
vertices outside $H$ to $0$. For $T\subseteq[n]$, every component of $H-(T\cap V(H))$ is
contained in a component of $G-T$, so $P_{T\cap V(H)}(H)\subseteq P_T(G)$; hence
$J_H^{(s)}\subseteq P_T(G)^s$ for all $T$, that is, $J_H^{(s)}\subseteq J_G^{(s)}\cap S_H$.
Conversely, for $T'\subseteq V(H)$ put $T=T'\cup([n]\setminus V(H))$; then $G-T=H-T'$, so
$P_T(G)=P_{T'}(H)S+(x_u,y_u : u\notin V(H))$ and $\pi(P_T(G)^s)=P_{T'}(H)^s$. An element
$f\in J_G^{(s)}\cap S_H$ satisfies $f=\pi(f)\in\pi(P_T(G)^s)=P_{T'}(H)^s$ for every
$T'\subseteq V(H)$, whence $f\in J_H^{(s)}$.
The second equality follows in the same way, since $\pi$ maps $J_G^s$ onto $J_H^s$ and
$J_G^s\cap S_H$ is fixed by $\pi$. The last assertion follows from the two equalities.
\end{proof}

So the graphs for which ordinary and symbolic powers agree are closed under passing to
induced subgraphs. They are also closed under disjoint unions.

\begin{proposition}\label{prop:components} \cite[Proposition 2.5]{EH}
Let $G$ be a graph with connected components $G_1,\dots,G_c$. Then $J_G^{(s)}=J_G^s$ for
all $s\ge1$ if and only if $J_{G_i}^{(s)}=J_{G_i}^s$ for all $s\ge1$ and all $i$.
\end{proposition}

Hence the known classes listed in the Introduction and the classes obtained in Section \ref{sec:lcbei} (Theorems \ref{thm:forest} and \ref{thm:Fe}) may be combined componentwise: $J_G^{(s)}=J_G^s$ for all $s$ as soon as every connected component of $G$ belongs to one of them.

 For a graph $H$ on a vertex set $W$ we denote by $I(H)=(X_wX_{w'} : \{w,w'\}\in E(H))$ its
monomial \emph{edge ideal} in the polynomial ring $B=\K[X_w : w\in W]$. A \emph{vertex cover} of $H$ is a set $C\subseteq W$ meeting every edge of $H$, and the \emph{vertex cover number} $\tau(H)$ is the least cardinality of a vertex cover. The minimal primes of $I(H)$ are the
ideals $\p_C=(X_w : w\in C)$, where $C$ runs through the minimal vertex covers of $H$, and consequently
$I(H)^{(s)}=\bigcap_C\p_C^s$; in particular $I(H)^{(s)}$ is a monomial ideal, and a monomial $M$ lies in $I(H)^{(s)}$ if and only if $\deg_C M\ge s$ for every minimal vertex cover $C$, where $\deg_CM$ is the total degree of $M$ in the variables $X_w$, $w\in C$. By \cite{SVV}, $I(H)^{(s)}=I(H)^s$ for all $s$ if and only if $H$ is bipartite.

 For a radical ideal $I$ of big height $h$ in a regular ring containing a field one has $I^{(hr)}\subseteq I^r$ for all $r\ge1$ \cite{ELS,HH}. Following \cite{BoH}, the \emph{resurgence} of a proper ideal $I$ is
\[
\rho(I)= \sup\Bigl\{ \frac{s}{r}\ : I^{(s)}\nsubseteq I^r \Bigr\}.
\]
Thus $1\le\rho(I)\le h$, and $\rho(I)=1$ whenever $I^{(s)}=I^s$ for all $s$.

For a graph $H$ we denote by $H^*$ its \emph{whisker graph}, obtained from $H$ by adding,
for every vertex $w$ of $H$, a new vertex $u_w$ and the edge $\{w,u_w\}$. For instance, the net is the whisker graph of the triangle.

\section{$d$-sequences and powers}\label{sec:powers}

In this section we study the associated primes and the depth of the powers of an ideal generated by a $d$-sequence. The results are purely ring-theoretic and will be applied to binomial edge ideals in Sections \ref{sec:bei} and \ref{sec:lcbei}. We use the notation of Section \ref{sec:prelim}: $R$ is a Noetherian ring, $a_1,\dots,a_m$ a sequence in $R$, $\q_k=(a_1,\dots,a_{k-1})$ and $I=(a_1,\dots,a_m)$.

When the ideals $\q_k$ are radical, the $d$-sequence property is a condition on
minimal primes.

\begin{proposition}\label{cor:radical}
Assume that $a_1,\dots,a_m$ minimally generate $I$ and that the ideals $\q_k$,
$1\le k\le m$, are radical (for $k=1$ this means that $R$ is reduced). Then $a_1,\dots,a_m$ is a $d$-sequence if and only if, for
every $k$, each minimal prime of $\q_k$ which contains $a_k$ contains $I$. In this case
$(\q_k:a_k)$ is the intersection of the minimal primes of $\q_k$ which do not contain $I$.
\end{proposition}

\begin{proof}
Since $\q_k$ is radical, $(\q_k:a_k)$ is the intersection of the minimal primes of $\q_k$
not containing $a_k$. Suppose that every minimal prime of $\q_k$ containing $a_k$ contains
$I$. Then $(\q_k:a_k)\cap I$ is contained in every minimal prime of $\q_k$, hence in
$\q_k$, and the sequence is a $d$-sequence by Lemma \ref{lem:dseq}. Moreover a minimal
prime of $\q_k$ contains $a_k$ if and only if it contains $I$, which gives the last
assertion. Conversely, let the sequence be a $d$-sequence and let $\p$ be a minimal prime
of $\q_k$ with $a_k\in\p$ and $I\not\subseteq\p$. By Lemma \ref{lem:dseq},
$I(\q_k:a_k)\subseteq\q_k\subseteq\p$, so $(\q_k:a_k)\subseteq\p$. Some minimal prime of
$\q_k$ does not contain $a_k$, for otherwise $(\q_k:a_k)=R$ and $a_k\in\q_k$, contradicting
minimal generation; as $(\q_k:a_k)$ is the intersection of these finitely many primes, $\p$
contains a minimal prime $\p'$ of $\q_k$ with $a_k\notin\p'$. Then $\p'=\p$, a
contradiction.
\end{proof}

In the rest of this section $a_1,\dots,a_m$ is a $d$-sequence, and
\[
U_k=(\q_k:a_k)=(\q_k:I)~(1\le k\le m);
\]
see Lemma \ref{lem:dseq}. Thus $U_k=\q_k$ exactly when $a_k$ is a non-zero-divisor modulo
$\q_k$, and \eqref{eq:huneke} reads $U_k\cap I^n=\q_kI^{n-1}$.

The following properties of $d$-sequences are standard; see \cite{Hu2}.
\begin{lemma}\label{lem:powerseq}
Let $a_1,\dots,a_m$ be a $d$-sequence generating $I$.
\begin{enumerate}
\item $U_1\subseteq U_k$ for all $k$, and $(I^n:a_1)=I^{n-1}+U_1$ for all $n\ge1$. Hence
multiplication by $a_1$ induces an exact sequence
\[
0\to R/(I^{n-1}+U_1)\xrightarrow{\ a_1\ }R/I^n\to R/(I^n+a_1R)\to0 .
\]
\item The images of $a_1,\dots,a_m$ in $R/U_1$ form a $d$-sequence whose first element is
a non-zero-divisor, and the corresponding colon ideals are $U_k/U_1$, $1\le k\le m$.
\item If $m\ge2$, the images of $a_2,\dots,a_m$ in $R/a_1R$ form a $d$-sequence, and the
corresponding colon ideals are $U_k/a_1R$, $2\le k\le m$.
\end{enumerate}
\end{lemma}

\begin{proof}
The inclusion $U_1=(0:I)\subseteq(\q_k:I)=U_k$ is clear, and the formula $(I^n:a_1)=I^{n-1}+(0:a_1)$ in (1) is due to Huneke \cite[Theorem 2.1]{Hu2}; see also \cite[Observation~2.4]{SZ2023}. The exact sequence follows, since the kernel of multiplication by $a_1$ on $R/I^n$ is $(I^n:a_1)/I^n$.
 Part (3) is immediate from Definition \ref{def:dseq}, once one notes that the images of $a_2,\dots,a_m$ minimally generate $I/a_1R$: if $a_k\in(a_l : l\ne k,\ l\ge2)+a_1R$ for some $k\ge2$, then $a_k\in(a_l : l\ne k)$. Part (2) is contained in \cite{Hu2}; since we need the explicit form of the colon ideals, we indicate the verification. By \eqref{eq:huneke}, $U_1\cap I=0$, so the images of the $a_k$ minimally generate $I(R/U_1)$: a relation $a_k=\sum_{l\ne k}r_la_l+u$ with $u\in U_1$ gives $u\in U_1\cap I=0$. If $xa_k\in\q_k+U_1\subseteq U_k$, then $xa_k^2\in\q_k$ and $x\in(\q_k:a_k^2)=U_k$; hence $((\q_k+U_1):a_k)=U_k$, and if moreover $x\in I+U_1$, then $x\in(U_k\cap I)+U_1=\q_k+U_1$ by \eqref{eq:huneke}. Now Lemma \ref{lem:dseq}, applied in $R/U_1$, gives (2).
\end{proof}

Parts (1) and (2) of Theorem \ref{thm:powers} below are a variant of Raghavan's
filtration theorem for ideals generated by quadratic sequences, a class containing
$d$-sequences \cite[Theorem 5.4]{Ra}; see \cite{JKS2} for a graded version.
Since we need the explicit ideals $I+U_k$, we include the short argument.

\begin{theorem}\label{thm:powers}
Let $a_1,\dots,a_m$ be a $d$-sequence generating $I$. Then for all $n\ge1$:
\begin{enumerate}
\item $\Ass(R/I^n)\subseteq\Ass(R/I)\cup\bigcup_{k=1}^m\Ass\bigl(R/(I+U_k)\bigr)$.
\item If $R$ is local, or if $R$ is a standard graded algebra over a field and the $a_k$
are homogeneous, then
\[
\depth R/I^n\ge\min\{\depth R/I,\ \depth R/(I+U_k) : 1\le k\le m\}.
\]
\item If $a_1$ is a non-zero-divisor, then $\Ass(R/I^n)\subseteq\Ass(R/I^{n+1})$.
\item If $\p\in\Ass(R/I^n)\setminus\Ass(R/I)$, then $IR_\p$ is not generated by a regular
sequence.
\item If $\p\supseteq I$ is a prime with $\mu(IR_\p)=\height\p$, then $\p\in\Ass(R/I^n)$
for some $n\ge1$.
\end{enumerate}
\end{theorem}

\begin{proof}
(1), (2) We use induction on $m+n$, for all rings and all $d$-sequences simultaneously; the statement for $(m,n)$ is deduced from the statements for $(m,n-1)$ and $(m-1,n)$. For $n=1$ there is
nothing to prove. Let $n\ge2$ and consider the exact sequence of Lemma
\ref{lem:powerseq}(1). Its left-hand term is $R'/(IR')^{n-1}$ with $R'=R/U_1$. By Lemma
\ref{lem:powerseq}(2) and the induction hypothesis, applied to $R'$ and the $d$-sequence of length $m$ formed by the images of the $a_k$, the associated primes
of this module lie in
$\Ass(R/(I+U_1))\cup\bigcup_k\Ass(R/(I+U_k+U_1))$, and $U_1\subseteq U_k$. The right-hand
term is $R/I$ if $m=1$, since then $I^n+a_1R=I$. If $m\ge2$ it is $\bar R/\bar I^n$, where $\bar R=R/a_1R$ and
$\bar I=I\bar R$ is generated by a $d$-sequence of length $m-1$ with colon ideals
$U_k/a_1R$ (Lemma \ref{lem:powerseq}(3)); by induction its associated primes lie in
$\Ass(R/I)\cup\bigcup_{k\ge2}\Ass(R/(I+U_k))$. This proves (1), and (2) follows in the
same way, since the depth of the middle term of a short exact sequence is at least the
minimum of the depths of the outer terms; in the graded case the exact sequence of
Lemma \ref{lem:powerseq}(1) is graded up to a shift of degrees, which does not affect the
depth.

(3) If $U_1=0$, the exact sequence embeds $R/I^n$ into $R/I^{n+1}$.

(4) Suppose that $IR_\p$ is generated by a regular sequence. Then the modules
$I^jR_\p/I^{j+1}R_\p$ are free over $R_\p/IR_\p$, so
$\Ass(R_\p/I^nR_\p)=\Ass(R_\p/IR_\p)$, and $\p\in\Ass(R/I^n)$ implies $\p\in\Ass(R/I)$.

(5) The ideal $I$ is of linear type \cite{C1985}, and so is $IR_\p$, since Rees algebras
and symmetric algebras commute with localization. Hence the fiber cone of $IR_\p$ is the
symmetric algebra of the vector space $IR_\p/\p IR_\p$ over the residue field of $R_\p$,
and the analytic spread $\ell(IR_\p)$ equals $\mu(IR_\p)=\dim R_\p$. By Burch's inequality
\eqref{eq:burch}, $\depth R_\p/I^nR_\p=0$ for some $n$.
\end{proof}

Since the analytic spread is at most the dimension, the proof of (5) shows that
$\mu(IR_\p)\le\height\p$ for every prime $\p\supseteq I$; so (5) concerns the primes at
which $I$ needs as many generators as possible. Parts (4) and (5) bound the set of
embedded primes of the powers from above and from below.

\begin{corollary}\label{cor:symbolic}
Let $a_1,\dots,a_m$ be a $d$-sequence generating a radical ideal $I$. Suppose that for
every $k$ and every $\p\in\Ass(R/(I+U_k))$, either $\p$ is a minimal prime of $I$ or
$IR_\p$ is generated by a regular sequence. Then
\[
\Ass(R/I^n)=\Min(I)~\text{and}~ I^{(n)}=I^n~\text{for all } n\ge1 .
\]
Suppose moreover that $R$ is local, or standard graded with homogeneous $a_k$, that
$\depth R/(I+U_k)\ge\depth R/I$ for all $k$, and that $I$ has a minimal prime $\p$ with
$\dim R/\p=\depth R/I$. Then $\depth R/I^n=\depth R/I$ for all $n\ge1$.
\end{corollary}

\begin{proof}
The first assertion follows from Theorem \ref{thm:powers}(1),(4), since an ideal without
embedded primes is the intersection of its minimal primary components. For the second,
$\depth R/I^n\ge\depth R/I$ by Theorem \ref{thm:powers}(2), and
$\depth R/I^n\le\dim R/\p$ for every $\p\in\Ass(R/I^n)$.
\end{proof}

Conversely, by Theorem \ref{thm:powers}(5), if $I$ is radical and $I^{(n)}=I^n$ for all
$n$, then $\mu(IR_\p)<\height\p$ for every prime $\p\supseteq I$ which is not minimal
over $I$.

For the last element of the sequence the ideal $I+U_m$ can be controlled by depth.

\begin{lemma}\label{lem:laststep}
Let $a_1,\dots,a_m$ be a $d$-sequence generating $I$. Then
\[
\Ass\bigl(R/(I+U_m)\bigr)\subseteq\Ass(R/I)\cup\{\p\in V(I+U_m) : \depth(R/\q_m)_\p\le1\}.
\]
If $R$ is local, or standard graded with homogeneous $a_k$, then
\[
\depth R/(I+U_m)\ge\min\{\depth R/\q_m-1,\ \depth R/I\}.
\]
\end{lemma}

\begin{proof}
We have $I+U_m=U_m+a_mR$, the element $a_m$ is a non-zero-divisor on $R/U_m$ because
$(U_m:a_m)=(\q_m:a_m^2)=U_m$, and multiplication by $a_m$ gives an exact sequence
$0\to R/U_m\to R/\q_m\to R/I\to0$. Let $\p\in\Ass(R/(U_m+a_mR))$. Then
$\depth(R/U_m)_\p=1$, and the exact sequence shows that $\depth(R/\q_m)_\p\le1$ or
$\depth(R/I)_\p=0$. The depth estimate is proved in the same way.
\end{proof}

\begin{example}\label{ex:hyperplanepowers}
Let $R=\K[x,y_1,\dots,y_d]$, $d\ge2$, and $a_k=xy_k$, so that
$I=(xy_1,\dots,xy_d)=(x)\cap(y_1,\dots,y_d)$. For $k>1$, the ideals
$\q_k=(x)\cap(y_1,\dots,y_{k-1})$ are radical, and the only minimal prime of $\q_k$
containing $xy_k$ is $(x)$, which contains $I$. So $a_1,\dots,a_d$ is a $d$-sequence by
Proposition \ref{cor:radical}, with $U_1=0$ and $U_k=(y_1,\dots,y_{k-1})$ for $k\ge2$, and
$I+U_k=(y_1,\dots,y_{k-1},x)\cap(y_1,\dots,y_d)$. The first prime is not minimal over $I$,
but at this prime $I$ is generated by $x$. So Corollary \ref{cor:symbolic} applies, in
accordance with $I^n=(x^n)\cap(y_1,\dots,y_d)^n$. The example shows that the inclusion of
Theorem \ref{thm:powers}(1) can be strict, and that part (4) of the theorem is needed.
\end{example}

\medskip
We now turn to almost complete intersections. For an ideal generated by a regular sequence and one further element the two bounds of
Theorem \ref{thm:powers} meet. In the rest of this section $m\ge2$, the $d$-sequence
$a_1,\dots,a_m$ is such that $a_1,\dots,a_{m-1}$ is a regular sequence, and we write
\[
\q=\q_m=(a_1,\dots,a_{m-1}),~ a=a_m,~ U=U_m=(\q:a)=(\q:I).
\]
By Lemma \ref{lem:dseq} this is the situation whenever $a_1,\dots,a_m$ minimally generate
$I$, the elements $a_1,\dots,a_{m-1}$ form a regular sequence, and $(\q:a^2)=(\q:a)$. The
last condition holds, for instance, if $\q$ is radical: then $ra^2\in\q$ implies
$(ra)^2\in\q$ and hence $ra\in\q$. We do not assume that $I$ is unmixed or that
$R/I$ is Cohen--Macaulay. If $R$ is Cohen--Macaulay, every minimal prime of $I$ has
height $m-1$ or $m$, and we put
\[
\mathcal A(I)=\{\p\in V(I)\setminus\Min(I) : \height\p=m \text{ and } \mu(IR_\p)=m\}.
\]
For a prime $\p\supseteq I$ of height $m$ which is not minimal over $I$, the ideal
$IR_\p$ has height $m-1$; so $\mu(IR_\p)\in\{m-1,m\}$, and $\mu(IR_\p)=m-1$ if and only
if $IR_\p$ is generated by a regular sequence. Thus $\mathcal A(I)$ is the set of
non-minimal primes of height $m$ at which $I$ is not a complete intersection.

\begin{lemma}\label{lem:linkage}
Let $(R,\m)$ be a Gorenstein local ring of dimension $m\ge1$, let $a_1,\dots,a_{m-1}$ be a
regular sequence, $\q=(a_1,\dots,a_{m-1})$, $a\in\m$, $I=\q+aR$ and $U=(\q:a)$. Suppose
that $U\cap I=\q$, that $A=R/I$ has dimension $1$, and that
$\mu(I)=m$. Then $H^0_\m(I/I^2)\ne0$; in
particular $\m\in\Ass(R/I^2)$. If moreover $A$ is Cohen--Macaulay, then $I/I^2$ is not a torsion-free $A$-module.
\end{lemma}

\begin{proof}
Set $h=m-1$. Since $\q$ is generated by a regular sequence of length $h$ and $\dim(R/I)=1$, we have $\height I=h$ and $\mu(I)=h+1$.

We first show that $I$ is generically a complete intersection. Let $\mathfrak p\in\operatorname{Min}(I)$.
Since $\dim(R/I)=1$, a minimal prime $\mathfrak p$ of $I$ is properly contained in $\mathfrak m$. Moreover,
$\mathfrak q\subseteq\mathfrak p$, so $h\le \height\mathfrak p\le m-1=h$. Hence $B=R_{\mathfrak p}/\mathfrak qR_{\mathfrak p}$ is Artinian. Localizing $U\cap I=\q$ yields $(0:_B\bar a)\cap\bar aB=0$.
Since $\bar a$ belongs to the maximal ideal
of $B$, it is nilpotent. Thus $\bar a=0$,
for otherwise its highest nonzero power
would belong to $(0:_B\bar a)\cap\bar aB$.
Consequently, $I_{\mathfrak p}=\q R_{\mathfrak p}$,
and hence $I$ is generically a complete
intersection.

Since an infinite residue field is a standing hypothesis in \cite{Br}, we may assume that the residue field of $R$ is infinite: the extension $R\to R'=R[X]_{\m R[X]}$ is faithfully flat and local, $R'$ is Gorenstein of dimension $m$, the images of $a_1,\dots,a_{m-1}$ form a regular sequence, $\mu(IR')=\mu(I)$, the equality $UR'\cap IR'=\q R'$ holds by flatness, $R'/IR'$ has dimension $1$, and $H^0_{\m R'}(IR'/I^2R')=H^0_\m(I/I^2)\otimes_RR'$ vanishes if and only if $H^0_\m(I/I^2)$ does.
Now $R$ is Gorenstein, and $I$ satisfies the two standing hypotheses of \cite{Br}, namely (1.1) ``$\mu_{\p}(I)=h$ for all $\p\in\Min(R/I)$'' and (1.2) ``$\mu(I)\le h+1$'', where $h=\height I$: the first was shown above, and the second is $\mu(I)=h+1$. Neither unmixedness of $I$ nor the Cohen--Macaulay property of $A$ is required there. In this situation \cite[Proposition~5.1]{Br} states that
\[
\mu(I)=h
\iff
\depth_A(I/I^2)=\dim A ,
\]
where the depth of $I/I^2$ is taken with respect to the maximal ideal of $R$, which is the same as its depth as an $A$-module. (We do not know a proof of this equivalence avoiding the canonical module of $R$, which is where the Gorenstein hypothesis enters; see Remark \ref{rem:brodmann}(a).)
Since $\mu(I)=h+1$ and $\dim A=1$, we obtain
\[
\depth_A(I/I^2)=0,
\]
that is, $H^0_{\m}(I/I^2)\ne0$. The inclusion
$I/I^2\hookrightarrow R/I^2$ then implies $\m\in\Ass (R/I^2)$. If $A$ is
Cohen--Macaulay, then, $A$ being one-dimensional, a finitely generated $A$-module is torsion-free if and only if its depth is positive; so
$I/I^2$ is not torsion-free over $A$.
\end{proof}

\begin{theorem}\label{thm:aci}
Let $R$ be a Cohen--Macaulay ring and $m\ge2$. Let $a_1,\dots,a_m$ be a $d$-sequence
generating a radical ideal $I$, such that $a_1,\dots,a_{m-1}$ is a regular sequence. Then:
\begin{enumerate}
\item $\Ass(R/I^n)\subseteq\Ass(R/I^{n+1})\subseteq\Min(I)\cup\mathcal A(I)$ for all
$n\ge1$; in particular $\mathcal A(I)$ is finite.
\item $\Ass(R/I^n)=\Min(I)\cup\mathcal A(I)$ for all $n\gg0$.
\item If $R_\p$ is Gorenstein for every $\p\in\mathcal A(I)$, for instance if $R$ is
Gorenstein, then $\Ass(R/I^n)=\Min(I)\cup\mathcal A(I)$ for all $n\ge2$.
\item The following are equivalent:
\begin{enumerate}
\item[(a)] $I^{(n)}=I^n$ for all $n\ge1$;
\item[(b)] $\mathcal A(I)=\emptyset$, that is, $IR_\p$ is a complete intersection for
every prime $\p\supseteq I$ of height $m$ which is not minimal over $I$.
\end{enumerate}
If $R_\p$ is Gorenstein for every $\p\in\mathcal A(I)$, for instance if $R$ is Gorenstein, they are also equivalent to
\begin{enumerate}
\item[(c)] $I^{(n)}=I^n$ for some $n\ge2$;
\item[(d)] $I^{(2)}=I^2$.
\end{enumerate}
\end{enumerate}
\end{theorem}

\begin{proof}
(1) The first inclusion is Theorem \ref{thm:powers}(3). Let
$\p\in\Ass(R/I^n)\setminus\Min(I)$. As $I$ is radical, $\p\notin\Ass(R/I)$. For $k<m$ we
have $U_k=\q_k$ and $I+U_k=I$, so $\p\in\Ass(R/(I+U))$ by Theorem \ref{thm:powers}(1), and
$\depth(R/\q)_\p\le1$ by Lemma \ref{lem:laststep}. Since $R$ is Cohen--Macaulay and $\q$
is generated by a regular sequence of length $m-1$, this means $\height\p\le m$. If
$\height\p=m-1$, then $\p$ would be minimal over $\q$ and hence over $I$. So
$\height\p=m$, and $IR_\p$ is not generated by a regular sequence by Theorem
\ref{thm:powers}(4); thus $\p\in\mathcal A(I)$. Finally, by Theorem \ref{thm:powers}(1)
the sets $\Ass(R/I^n)$ are contained in a finite set which does not depend on $n$; as every
$\p\in\mathcal A(I)$ satisfies $\mu(IR_\p)=m=\height\p$ and therefore lies in
$\Ass(R/I^n)$ for some $n$ by Theorem \ref{thm:powers}(5), the set $\mathcal A(I)$ is
finite.

(2) By the proof of (1), every $\p\in\mathcal A(I)$ lies in $\Ass(R/I^n)$ for some $n$, and
$\mathcal A(I)$ is finite; since the sets $\Ass(R/I^n)$ increase with $n$, they contain
$\mathcal A(I)$ for all $n\gg0$. Now use (1).

(3) Let $\p\in\mathcal A(I)$. We verify the hypotheses of Lemma \ref{lem:linkage} for the
ring $R_\p$, of dimension $m$, and the images of $a_1,\dots,a_m$. The equality
$U\cap I=\q$ is \eqref{eq:huneke} for $n=1$ and $k=m$, and it localizes. The ring
$A=(R/I)_\p$ has dimension at least $1$ because $\p$ is not minimal over
$I$, and at most $\dim(R/\q)_\p=1$. Finally $\mu(IR_\p)=m$. Hence $\p\in\Ass(R/I^2)$, and (3) follows from
(1).

(4) We have $I^{(n)}=I^n$ if and only if $\Ass(R/I^n)=\Min(I)$. So (a)$\Leftrightarrow$(b)
follows from (1) and (2), and (a)$\Rightarrow$(d)$\Rightarrow$(c) is trivial. If $R_\p$ is
Gorenstein for every $\p\in\mathcal A(I)$ and $I^{(n)}=I^n$ for some $n\ge2$, then $\mathcal A(I)=\emptyset$ by (3).
\end{proof}

\begin{remark}\label{rem:brodmann}
(a) For an unmixed almost complete intersection $I$ in a Gorenstein local ring which is
generically a complete intersection, results of the type of Theorem \ref{thm:aci} are due
to \cite{Br}. The proof above shows why unmixedness is not needed: by Lemma \ref{lem:laststep} the candidates for
embedded primes have height exactly $m$, and at such a prime $R/I$ is automatically
one-dimensional and Cohen--Macaulay. This is the situation for the binomial edge ideals of cycles treated in Section \ref{sec:lcbei}. The Gorenstein hypothesis in Theorem \ref{thm:aci}(3),(4) enters only through Lemma \ref{lem:linkage}, at the primes of $\mathcal A(I)$; we do not know whether (c) implies (b) in Theorem \ref{thm:aci}(4) for Cohen--Macaulay rings in general; see Question \ref{que:CM} below.

(b) Every prime $\p\supseteq I+U$ of height $m$ is minimal over $I+U$, because $a$ is a
non-zero-divisor on $R/U$ and $\dim(R/U)_\p\le\dim(R/\q)_\p=1$. So, by Lemma
\ref{lem:laststep}, the right-hand side of Theorem \ref{thm:powers}(1) is here the union
of $\Min(I)$ and of the set of all primes of height $m$ containing $I+U$, while by Theorem
\ref{thm:aci} the large powers of $I$ retain, besides $\Min(I)$, exactly those of these
primes at which $I$ is not a complete intersection. This is the role of parts (4) and (5) of Theorem
\ref{thm:powers}; compare Example \ref{ex:hyperplanepowers}.
\end{remark}

\begin{question}\label{que:CM}
Let $R$ be a Cohen--Macaulay ring and let $I$ be a radical ideal generated by a $d$-sequence $a_1,\dots,a_m$ such that $a_1,\dots,a_{m-1}$ is a regular sequence. If $I^{(n)}=I^n$ for some $n\ge2$, does it follow that $I^{(n)}=I^n$ for all $n$? Equivalently, does $\mathcal A(I)\subseteq\Ass(R/I^2)$ hold without the Gorenstein hypothesis of Theorem \ref{thm:aci}(3)?
\end{question}

\section{Graphs whose edge binomials form a $d$-sequence}\label{sec:bei}

The edge binomials of a graph $G$ are linearly
independent quadrics, so in any order they minimally generate $J_G$. In this section, we characterize the graphs whose edge binomials admit an ordering that forms a $d$-sequence. This is a genuine restriction, since a binomial edge ideal may be generated by a $d$-sequence even though its edge binomials do not form a $d$-sequence under any ordering; see \cite[Remark~4.12]{JKS1}.

 Let $H$ be a subgraph of $G$ on the same vertex set $[n]$, and let $T\subseteq[n]$. For an edge $e\in E(G)\setminus E(H)$ we say that $e$ \emph{merges at}
$T$ (in $H$) if $e\cap T=\emptyset$ and the ends of $e$ lie in different components of
$H-T$. By Proposition \ref{lem:membership} this happens exactly when $f_e\notin P_T(H)$.

\begin{definition}\label{def:admissible}
Let $H$ be a subgraph of $G$ and $e\in E(G)\setminus E(H)$. The edge $e$ is
\emph{admissible for $(H,G)$} if $\comp(H-T)=\comp(G-T)$ for every $T\in\cC(H)$ at which
$e$ does not merge.
\end{definition}

By Proposition \ref{lem:membership}, $e$ is admissible for $(H,G)$ exactly when every minimal
prime of $J_H$ containing $f_e$ contains $J_G$.

\begin{theorem}\label{thm:criterion}
Let $e_1,\dots,e_m$ be an ordering of $E(G)$, and let $G_k$ be the subgraph with edges
$e_1,\dots,e_k$. The sequence $f_{e_1},\dots,f_{e_m}$ is a $d$-sequence if and only if
$e_k$ is admissible for $(G_{k-1},G)$ for every $k$. Moreover, for every ordering,
\begin{equation}\label{eq:Uk}
J_{G_{k-1}}:f_{e_k}=\bigcap\{P_T(G_{k-1}) : T\in\cC(G_{k-1}),\ e_k \text{ merges at } T\}
\end{equation}
for every $k$.
\end{theorem}

\begin{proof}
Here $\q_k=J_{G_{k-1}}$ is radical with minimal primes $P_T(G_{k-1})$,
$T\in\cC(G_{k-1})$, by Theorem \ref{thm:HHHKR} (for $k=1$, $\q_1=0=P_\emptyset(G_0)$ with $G_0$ the edgeless graph on $[n]$, and $\cC(G_0)=\{\emptyset\}$), and $f_{e_k}\in P_T(G_{k-1})$ if and only
if $e_k$ does not merge at $T$. Now apply Proposition \ref{cor:radical} with $I=J_G$;
\eqref{eq:Uk} holds for every ordering, because $J_{G_{k-1}}$ is radical.
\end{proof}

Thus an ordering of $E(G)$ is a $d$-ordering of $G$ (see Section \ref{sec:prelim}) if and only if each $e_k$ is admissible for $(G_{k-1},G)$. The last edge is always admissible, since $G=G_{m-1}+e_m$ and adding an edge that does not merge at $T$ leaves the component partition unchanged. Moreover, if the endpoints of $e_k$ lie in the same connected component of $G_{k-1}$, then admissibility at $T=\emptyset$ gives $\comp(G_{k-1})=\comp(G)$. Consequently, if $G$ contains a cycle, the edges preceding the first edge that closes a cycle form a spanning forest of $G$ with the same connected components as $G$.

\begin{proposition}\label{prop:LF}
Let $G$ be a graph on $[n]$. The edge binomials of $G$ form a regular sequence $($in one, equivalently every, order$)$ if and only if $G$ is a linear forest. In this case $\cC(G)$ consists of the sets of interior vertices of $G$ no two of which are adjacent, and all minimal primes of $J_G$ have height $|E(G)|$.
\end{proposition}

\begin{proof}
Since the edge binomials are homogeneous of positive degree and $S$ is Cohen--Macaulay, they form a regular sequence in some, equivalently every, order if and only if $J_G$ is a complete
intersection; by \cite[Corollary 1.2]{EHH} and \cite[Theorem 2.2]{Ri} this is the case if and only if every component of $G$ is a path. For a linear forest the description of $\cC(G)$ is immediate from
\eqref{eq:cutset}, and a complete intersection is unmixed.
\end{proof}

Consequently, if $H$ and $H+e$ are linear forests, then no minimal prime of $J_H$ contains $f_e$, and $e$ is admissible for $(H,G)$.

\begin{lemma}\label{lem:star}
Let $H$ be a subgraph of $G$, $v$ a vertex and $e=\{v,w\}\in E(G)\setminus E(H)$. Suppose
that $w$ has degree at most $1$ in $H$ and that $w$ is not connected to $v$ in $H$. Then
every $T\in\cC(H)$ at which $e$ does not merge contains $v$. If moreover every edge of
$E(G)\setminus E(H)$ contains $v$, then $e$ is admissible for $(H,G)$.
\end{lemma}

\begin{proof}
Let $T\in\cC(H)$ be such that $e$ does not merge at $T$. Then $w\notin T$ by
\eqref{eq:cutset}, and $w$ is not connected to $v$ in $H-T$. Hence $v\in T$. Under the
additional hypothesis $G-T$ and $H-T$ are the same graph.
\end{proof}

In a $d$-ordering the initial edges form linear forests until, at some step, they no
longer do. We determine exactly which edges can be added to a linear forest.

Let $F$ be a linear forest contained in $G$. An edge $g=\{a,b\}\in E(G)\setminus E(F)$ is
\emph{crossing} if $a$ and $b$ lie on different paths of $F$, and a \emph{chord} if they
lie on the same path. For a chord, $a$ and $b$ are not adjacent in $F$, so the open
segment $(a,b)$ of vertices strictly between them is non-empty and consists of interior
vertices. By Proposition \ref{prop:LF}:
\begin{equation}\label{eq:star}
\begin{array}{l}\text{for } T\in\cC(F):\quad g \text{ merges at } T \iff\\
a,b\notin T \text{ and } \bigl(g \text{ is crossing or } T\cap(a,b)\ne\emptyset\bigr).
\end{array}
\end{equation}

\begin{theorem}\label{thm:firststep}
Let $F$ be a linear forest contained in $G$, let $e=\{i,j\}\in E(G)\setminus E(F)$ and
$X=E(G)\setminus(E(F)\cup\{e\})$.
\begin{itemize}
\item[(A)] If $e$ is crossing, then $e$ is admissible for $(F,G)$ if and only if every
edge of $X$ contains every end of $e$ which is an interior vertex of $F$.
\item[(B)] If $e$ is a chord of a path $P=p_1,\dots,p_s$ of $F$, say $i=p_\alpha$,
$j=p_\beta$ with $\alpha+2\le\beta$ (after reversing the orientation of $P$ if necessary), then $e$ is admissible for $(F,G)$ if and only if
\begin{enumerate}
\item every edge of $X$ is a chord of $P$, and
\item every edge $\{p_\gamma,p_\delta\}$ of $X$ with $\gamma<\delta$ satisfies
$\alpha\le\gamma$ and $\delta\le\beta$; moreover $\gamma=\alpha$ if $\alpha>1$, and
$\delta=\beta$ if $\beta<s$.
\end{enumerate}
\end{itemize}
\end{theorem}

\begin{proof}
Call $T\in\cC(F)$ \emph{bad} if $\comp(F-T)\ne\comp(G-T)$, that is, if some edge of
$E(G)\setminus E(F)$ merges at $T$. Then $e$ is admissible if and only if $e$ merges at
every bad $T$.

(A) By \eqref{eq:star}, $e$ merges at $T$ if and only if $i,j\notin T$. So $e$ is
admissible if and only if no bad set contains $i$ or $j$. Only interior vertices belong to
members of $\cC(F)$. (Note that if both ends of $e$ are interior, the condition of (A) forces $X=\emptyset$.)

Assume the condition of (A) and let $T$ be bad, with $g$ merging at $T$. If, say, $i\in T$,
then $i$ is interior; moreover $g\ne e$ since $e$ does not merge at $T$, so $g\in X$ and
$i\in g$, contradicting $g\cap T=\emptyset$.

Conversely let $i$ be interior and $g=\{a,b\}\in X$ with $i\notin g$. If $g$ is crossing,
or $g$ is a chord with $i\in(a,b)$, then $T=\{i\}$ is bad by \eqref{eq:star}. Otherwise
$g$ is a chord and $i\notin(a,b)$. Pick $z\in(a,b)$. The neighbours of $z$ in $F$ lie in
the closed segment from $a$ to $b$, which does not contain $i$; so $i$ and $z$ are not
adjacent and $T=\{i,z\}\in\cC(F)$. It avoids $a,b$ and meets $(a,b)$, so $g$ merges at
$T$. In both cases a bad set contains $i$.

(B) By \eqref{eq:star}, $e$ merges at $T$ if and only if $i,j\notin T$ and
$T\cap(i,j)\ne\emptyset$.

 If $X$ contains a crossing edge then $\emptyset$ is bad and $e$ does not
merge at $\emptyset$. If $X$ contains a chord $\{a,b\}$ of a path other than $P$, pick
$z\in(a,b)$; then $\{z\}$ is bad and does not meet $(i,j)$. This proves (1). Let
$g=\{p_\gamma,p_\delta\}\in X$, $\gamma<\delta$. For every $\gamma<\mu<\delta$ the set
$\{p_\mu\}$ is bad, hence $\alpha<\mu<\beta$. With $\mu=\gamma+1$ and $\mu=\delta-1$ we
get $\alpha\le\gamma$ and $\delta\le\beta$. Suppose $\alpha>1$ and $\gamma>\alpha$. Then
$T=\{p_\alpha,p_{\gamma+1}\}$ consists of two non-adjacent interior vertices, avoids
$p_\gamma,p_\delta$ and meets $(p_\gamma,p_\delta)$. So $T$ is bad, but $e$ does not merge
at $T$. Hence $\gamma=\alpha$; the argument for $\delta$ is symmetric.

 Let $T$ be bad with $g=\{p_\gamma,p_\delta\}\in X\cup\{e\}$ merging at
$T$. Then $T$ meets $(p_\gamma,p_\delta)\subseteq(i,j)$. If $\alpha=1$ then $i$ is not
interior, so $i\notin T$. If $\alpha>1$ then $p_\gamma=i$ and $i\notin T$ because $g$
merges. The same holds for $j$. Hence $e$ merges at $T$.
\end{proof}

\begin{theorem}\label{thm:components}
A graph $G$ has a $d$-ordering if and only if at most one connected component of $G$ is
not a path and that component has a $d$-ordering.
\end{theorem}
\begin{proof}
The unicyclic case follows from \cite[Lemma~2.3]{ANK2}.
Suppose that $G$ admits a $d$-ordering $e_1,\ldots,e_m$
and is not a linear forest. Let $r$ be the smallest index
such that $G_r$ is not a linear forest, and set $F=G_{r-1}$.
By the admissibility of $e_r$ and Theorem~3.7, every edge
of $E(G)\setminus E(F)$ belongs to the connected component
$G_i$ containing $e_r$. Thus, every other connected component
of $G$ is a path. Moreover, the restriction of the given
$d$-ordering to $E(G_i)$ is a $d$-ordering of $G_i$.

Conversely, ordering the edges of the path components first,
followed by a $d$-ordering of the remaining component, if any,
gives a $d$-ordering of $G$, since admissibility is checked
componentwise and the initial path edges are admissible by
Proposition~\ref{prop:LF}.
\end{proof}

This is where the condition on the remaining components is that their binomial edge ideals are complete intersections; by Proposition \ref{prop:LF} this means that they are paths.

\begin{figure}[ht]
\centering
\begin{tikzpicture}[scale=0.8, every node/.style={circle,fill=black,inner sep=1.3pt}]
\begin{scope}
\node[label=below:$v$] (v) at (0,0) {};
\node[label=right:$x_1$] (a1) at (0,1) {}; \node (a2) at (0,2) {};
\node[label=right:$x_p$] (a3) at (0,3) {};
\draw (v)--(a1)--(a2)--(a3);
\node[draw=none,fill=none,rectangle] at (0,-1) {simple};
\end{scope}
\begin{scope}[xshift=3cm]
\node[label=below:$v$] (v) at (0,0) {};
\node[label=above:$x_1$] (b1) at (-1,1.5) {};
\node[label=above:$x_t$] (b2) at (0,1.5) {};
\node[label=above:$x_p$] (b3) at (1,1.5) {};
\draw (b1)--(b2)--(b3); \draw (v)--(b2);
\node[draw=none,fill=none,rectangle] at (0,-1) {type I};
\end{scope}
\begin{scope}[xshift=6.5cm]
\node[label=below:$v$] (v) at (0,0) {};
\node[label=above:$x_1$] (c1) at (-1,1.5) {}; \node (c2) at (0,1.5) {};
\node[label=above:$x_t$] (c3) at (1,1.5) {};
\node[label=above:$x_p$] (c4) at (2,1.5) {};
\draw (c1)--(c2)--(c3)--(c4); \draw (v)--(c1); \draw (v)--(c3);
\node[draw=none,fill=none,rectangle] at (0.3,-1) {type II};
\end{scope}
\begin{scope}[xshift=11cm]
\node[label=below:$v$] (v) at (0,0) {};
\node[label=above:$x_1$] (d1) at (-1.5,1.5) {}; \node (d2) at (-0.5,1.5) {};
\node[label=above:$x_t$] (d3) at (0.5,1.5) {};
\node[label=above:$x_p$] (d4) at (1.5,1.5) {};
\draw (d1)--(d2)--(d3)--(d4); \draw (v)--(d1); \draw (v)--(d3); \draw (v)--(d4);
\node[draw=none,fill=none,rectangle] at (0,-1) {type III};
\end{scope}
\end{tikzpicture}
\caption{The four kinds of branch at $v$. In each case the branch is the path
$Q=x_1,\dots,x_p$ drawn above $v$, and $N=N_G(v)\cap V(Q)$ is the set of ends of the
edges at $v$: from left to right $N=\{x_1\}$, $N=\{x_t\}$ with $1<t<p$,
$N=\{x_1,x_t\}$ with $1<t\le p$, and $N=\{x_1,x_t,x_p\}$ with $1<t<p$ (in each case up to
reversing the orientation of $Q$).}\label{fig:types}
\end{figure}
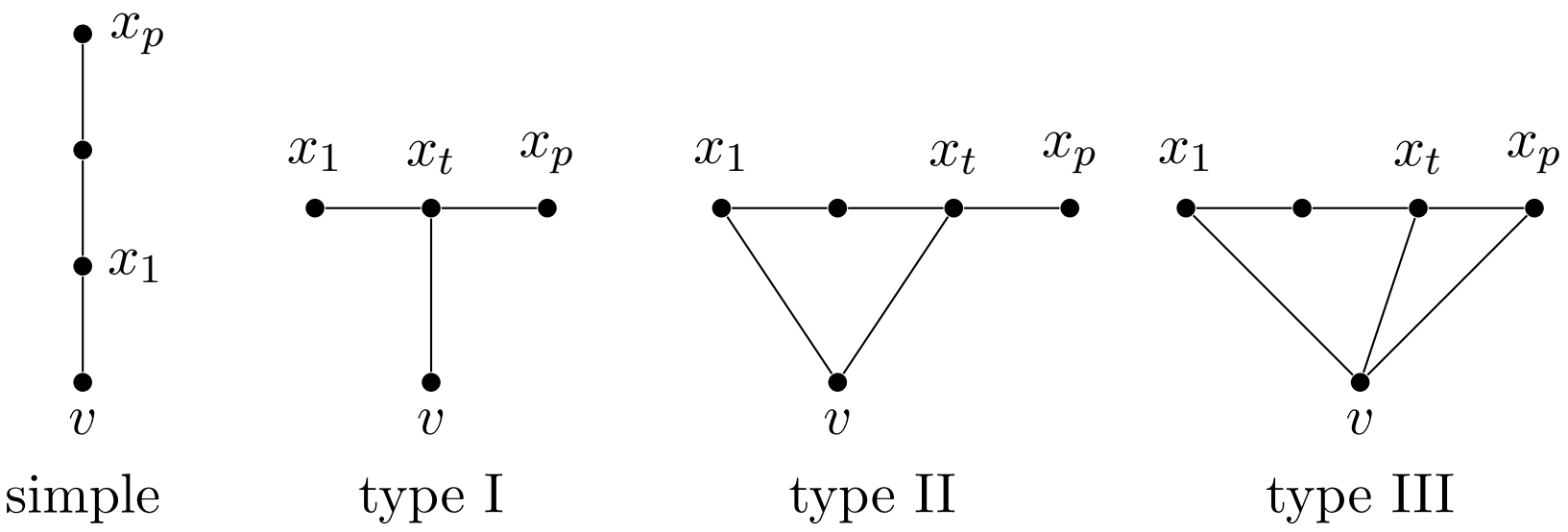

\begin{definition} \label{def.types}
    Let $G$ be a connected graph and $v$ a vertex. The components of $G-v$ are the \emph{branches} at $v$. Suppose that a branch $Q$ is a path $x_1,\dots,x_p$ and put $N=N_G(v)\cap V(Q)$. We say that $Q$ is
\begin{itemize}
\item \emph{simple} if $N=\{x_1\}$ or $N=\{x_p\}$;
\item of \emph{type I} if $N=\{x_t\}$ with $1<t<p$;
\item of \emph{type II} if $|N|=2$ and $N$ contains $x_1$ or $x_p$ (the case $N=\{x_1,x_p\}$, in which $v$ and $Q$ form a cycle, is included);
\item of \emph{type III} if $|N|=3$ and $N$ contains both $x_1$ and $x_p$.
\end{itemize}
Let $\cD$ be the class of connected graphs $G$ which have a vertex $v$ such that every branch at $v$ is a path, all branches except at most one are simple, and the exceptional branch, if present, is of type I, II or III; see Figure \ref{fig:types}.
\end{definition}

\begin{theorem}\label{thm:classification}
A connected graph $G$ has a $d$-ordering if and only if $G\in\cD$.
\end{theorem}

\begin{proof}
Let $v$ be as in the definition of $\cD$. Let $Q_1,\dots,Q_r$ be the simple branches,
attached to $v$ at their end vertices $q_1,\dots,q_r$, and let $Q=x_1,\dots,x_p$ be the
exceptional branch if there is one, oriented so that $x_1\in N_G(v)$ in types II and III.
Let $L$ be the linear forest $G-v$ with $v$ added as an isolated vertex. Order the edges
as follows:
\begin{enumerate}
\item the edges of $L$, in any order;
\item $vq_1,\dots,vq_r$;
\item for type I with $N=\{x_t\}$: $vx_t$; for type II with $N=\{x_1,x_t\}$: $vx_1$,
$vx_t$; for type III with $N=\{x_1,x_t,x_p\}$: $vx_1$, $vx_p$, $vx_t$.
\end{enumerate}
The steps in (1) are admissible by Proposition \ref{prop:LF}. Each step $vq_s$ in (2), and
the step $vx_1$ in (3), is admissible by Lemma \ref{lem:star}: all remaining edges contain
$v$, the new neighbour is an end of its branch and so has degree at most $1$, and its
branch is not yet joined to $v$. The last edge of the ordering is always admissible.

The only remaining step is $e=vx_p$ in type III. Here the subgraph $H$ formed by the preceding edges contains every edge of $G$
except $vx_p$ and $vx_t$. Let $T\in\cC(H)$ be such that $e$ does not merge at $T$; we must
show that $vx_t$ does not merge at $T$. Suppose it does: $v,x_t\notin T$ and $x_t$ is not
connected to $v$ in $H-T$. The path $x_t,x_{t-1},\dots,x_1,v$ lies in $H$, so $T$ contains
some $x_u$ with $u<t$. The vertex $x_p$ has degree $1$ in $H$, so $x_p\notin T$. Every
path in $H$ from $x_p$ to $v$ runs through $x_{p-1},\dots,x_1$, hence through $x_u$. So
$e$ merges at $T$, a contradiction.

Let $e_1,\dots,e_m$ be a $d$-ordering of the connected graph $G$. If $G$ is a linear
forest it is a path and any end vertex serves as $v$. Otherwise let $k_0$ be the first
index with $G_{k_0}$ not a linear forest, and put $F=G_{k_0-1}$, $e=e_{k_0}=\{i,j\}$ and
$X=\{e_l : l>k_0\}$. By Theorem \ref{thm:criterion}, $e$ is admissible for $(F,G)$, so
Theorem \ref{thm:firststep} applies. Since $F+e$ is not a linear forest, either $e$ is a
chord, or $e$ is crossing with an interior end. These cases are treated in Lemmas
\ref{lem:chord} and \ref{lem:crossing}.
\end{proof}

In Lemmas \ref{lem:chord} and \ref{lem:crossing} we keep the notation of the last paragraph
of the proof of Theorem \ref{thm:classification}: $G$ is a connected graph with a
$d$-ordering $e_1,\dots,e_m$ which is not a linear forest, $k_0$ is the first index with
$G_{k_0}$ not a linear forest, $F=G_{k_0-1}$, $e=e_{k_0}=\{i,j\}$ and $X=\{e_l : l>k_0\}$;
in particular $e$ is admissible for $(F,G)$.

\begin{lemma}\label{lem:chord}
If $e$ is a chord, then $G\in\cD$.
\end{lemma}

\begin{proof}
By Theorem \ref{thm:firststep}(B1) every edge of $G$ outside $F$ is a chord of the path
$P$ containing $i,j$. As $G$ is connected, $F=P=p_1,\dots,p_n$. Write $i=p_\alpha$,
$j=p_\beta$, $\alpha+2\le\beta$.

\vskip 2mm
\noindent
\textsc{Case $1<\alpha$ and $\beta<n$.} Then $X=\emptyset$ by Theorem
\ref{thm:firststep}(B2), and $G=P+e$. Take $v=p_\alpha$. The branch
$p_1,\dots,p_{\alpha-1}$ is simple, and the branch $p_{\alpha+1},\dots,p_n$ has
$N=\{p_{\alpha+1},p_\beta\}$, so it is of type II.

 \vskip 2mm
\noindent
\textsc{Case $\alpha=1$ and $\beta<n$} (the case $\alpha>1$, $\beta=n$ is symmetric). By
Theorem \ref{thm:firststep}(B2) every edge of $X$ has the form $\{p_\gamma,p_\beta\}$ with
$2\le\gamma\le\beta-2$. We claim $|X|\le1$. Otherwise let $e'=\{p_a,p_\beta\}$ be the edge
following $e$ in the ordering and $g=\{p_\gamma,p_\beta\}$ a later one, and let $H=P+e$.
Put $T=\{p_{\gamma-1},p_{\gamma+1}\}$. In $H-p_{\gamma+1}$ the vertex $p_\gamma$ has
$p_{\gamma-1}$ as its only neighbour, while $p_{\gamma-1}$ has a further neighbour
($p_{\gamma-2}$, or $p_\beta$ when $\gamma=2$); so $p_{\gamma-1}$ is a cut vertex of
$H-p_{\gamma+1}$. Symmetrically $p_{\gamma+1}$ is a cut vertex of $H-p_{\gamma-1}$. Hence
$T\in\cC(H)$. In $H-T$ the vertex $p_\gamma$ is isolated, so $g$ merges at $T$. Every
other vertex of $H-T$ is connected to $p_\beta$: those $p_\mu$ with $\mu\ge\gamma+2$ along
$P$, and those with $\mu\le\gamma-2$ along $P$ to $p_1$ and then by $e$. So $e'$ does not
merge at $T$ (whether or not $p_a\in T$), contradicting its admissibility for $(H,G)$. Now take $v=p_\beta$. The
branch $p_{\beta+1},\dots,p_n$ is simple. The branch $p_1,\dots,p_{\beta-1}$ has
$N=\{p_1,p_{\beta-1}\}$ (type II) if $X=\emptyset$ and
$N=\{p_1,p_\gamma,p_{\beta-1}\}$ (type III) otherwise.

 \vskip 2mm
\noindent
\textsc{Case $\alpha=1$ and $\beta=n$.} Then $H=P+e$ is a cycle $C$, and $\cC(C)$ consists
of $\emptyset$ and the sets of at least two pairwise non-adjacent vertices. We claim
$|X|\le1$. Otherwise let $e'=\{a,b\}$ follow $e$ and let $g=\{z,z'\}$ be a later edge; both
are chords of $C$ and we may assume $a\notin\{z,z'\}$. The vertices $z,z'$ cut $C$ into two
non-empty open arcs. Let $t$ be a vertex of the arc not containing $a$. Then $a$ and $t$
are not adjacent, $T=\{a,t\}\in\cC(C)$, $g$ merges at $T$ and $e'$ does not; a
contradiction. If $X=\emptyset$ take $v=p_1$: the single branch has $N$ equal to its two
ends (type II). If $X=\{\{a,b\}\}$ take $v=a$: the single branch $C-a$ has $N$ consisting
of its two ends and $b$ (type III).
\end{proof}

\begin{lemma}\label{lem:crossing}
If $e$ is crossing with an interior end $i$, then $G\in\cD$ with $v=i$.
\end{lemma}

The proof of Lemma \ref{lem:crossing} is a case analysis of some length; we give it in
Appendix \ref{app:crossing}, so as not to interrupt the line of the argument.

For $G\in\cD$ with vertex $v$, counting edges gives
$|E(G)|-n+1=\sum_Q(|N_Q|-1)$, the sum over the branches $Q$ at $v$, where
$N_Q=N_G(v)\cap V(Q)$. So the cycle rank of $G$ is $0$, $1$ or $2$ according to whether
the exceptional branch is absent or of type I, of type II, or of type III.

\begin{corollary}\label{cor:bicyclic}
Let $G$ be a connected graph with a $d$-ordering. Then $G$ has cycle rank at most $2$.
Moreover:
\begin{enumerate}
\item if $G$ is a tree, then $G$ has at most two vertices of degree at least $3$, and if
there are two, they are adjacent and one of them has degree $3$;
\item if $G$ is unicyclic, then $G$ consists of its cycle $C$, pendant paths attached at
one vertex $v$ of $C$, and at most one pendant path attached at a neighbour of $v$ on $C$;
\item if $G$ has cycle rank $2$, then $G$ is a cycle with one chord together with pendant
paths attached at one end of the chord.
\end{enumerate}
Conversely all these graphs have $d$-orderings. In particular $K_n$ has a $d$-ordering if
and only if $n\le3$. In all cases $G$ has at most two vertices of degree at least $3$, and at most one vertex of degree at least $4$.
\end{corollary}

\begin{proof}
The three cases correspond to the exceptional branch being absent or of type I, of type
II, and of type III. In type III, $v,x_1,\dots,x_p$ is a cycle with the chord $vx_t$, and
the simple branches are pendant paths at $v$.

For the last assertion let $v$ be as in the definition of $\cD$. Every vertex $w\ne v$ has
degree at most $2$ in the linear forest $G-v$, so $\deg_G(w)\le3$; only $v$ can have degree
at least $4$. Moreover $\deg_G(w)=3$ forces $w$ to be a neighbour of $v$ which is an
interior vertex of its branch. The simple branches are attached to $v$ at an end, and the
exceptional branch has at most one neighbour of $v$ in its interior, namely $x_t$ in types
I, II and III. Hence at most one vertex other than $v$ has degree $3$.
\end{proof}

\begin{figure}[ht]
\centering
\begin{tikzpicture}[scale=0.58, every node/.style={circle,fill=black,inner sep=1.2pt}]

\begin{scope}
\node[label=below:$v$] (v) at (0,0) {};
\node (a1) at (-1.6,0.8) {}; \node (a2) at (-2.6,1.4) {};
\node (b1) at (-1.2,-1.2) {}; \node (b2) at (-2.2,-1.8) {};
\node (c1) at (0.6,-1.4) {};
\node[label=above:$x_t$] (t) at (1.6,0.8) {};
\node (t1) at (2.8,1.4) {}; \node (t2) at (3.8,1.8) {};
\node (t3) at (2.2,-0.4) {}; \node (t4) at (2.8,-1.4) {};
\draw (v)--(a1)--(a2); \draw (v)--(b1)--(b2); \draw (v)--(c1);
\draw (v)--(t); \draw (t)--(t1)--(t2); \draw (t)--(t3)--(t4);
\node[draw=none,fill=none,rectangle] at (0.4,-3.2) {tree (1)};
\end{scope}

\begin{scope}[xshift=8cm]
\node[label=below:$v$] (v) at (0,0) {};
\node (c1) at (1.2,0.9) {}; \node (c2) at (1.9,2.1) {}; \node (c3) at (0.9,3.1) {};
\node (c4) at (-0.5,2.6) {}; \node[label=left:$x_t$] (c5) at (-1.0,1.2) {};
\draw (v)--(c1)--(c2)--(c3)--(c4)--(c5)--(v);
\node (p1) at (-1.4,-1.0) {}; \node (p2) at (-2.4,-1.6) {};
\node (p3) at (0.2,-1.4) {}; \node (p4) at (0.6,-2.6) {};
\node (q1) at (-2.4,1.6) {}; \node (q2) at (-3.6,1.9) {};
\draw (v)--(p1)--(p2); \draw (v)--(p3)--(p4); \draw (c5)--(q1)--(q2);
\node[draw=none,fill=none,rectangle] at (-0.6,-3.2) {unicyclic (2)};
\end{scope}

\begin{scope}[xshift=13cm]
\node[label=below:$v$] (v) at (0,0) {};
\node (c1) at (1.3,0.8) {}; \node (c2) at (1.9,2.1) {}; \node (c3) at (0.9,3.1) {};
\node[label=left:$x_t$] (c4) at (-0.6,2.5) {}; \node (c5) at (-1.1,1.2) {};
\draw (v)--(c1)--(c2)--(c3)--(c4)--(c5)--(v); \draw (v)--(c4);
\node (p1) at (-1.4,-1.0) {}; \node (p2) at (-2.4,-1.6) {};
\node (p3) at (0.4,-1.4) {}; \node (p4) at (0.8,-2.6) {};
\draw (v)--(p1)--(p2); \draw (v)--(p3)--(p4);
\node[draw=none,fill=none,rectangle] at (-0.3,-3.2) {bicyclic (3)};
\end{scope}
\end{tikzpicture}
\caption{The three shapes of a connected graph with a $d$-ordering (Corollary
\ref{cor:bicyclic}). In each case $v$ is the vertex of Definition \ref{def.types}, the
pendant paths at $v$ are the simple branches, and $x_t$ is the interior attachment vertex of
the exceptional branch, of type I, II and III respectively.}\label{fig:shapes}
\end{figure}
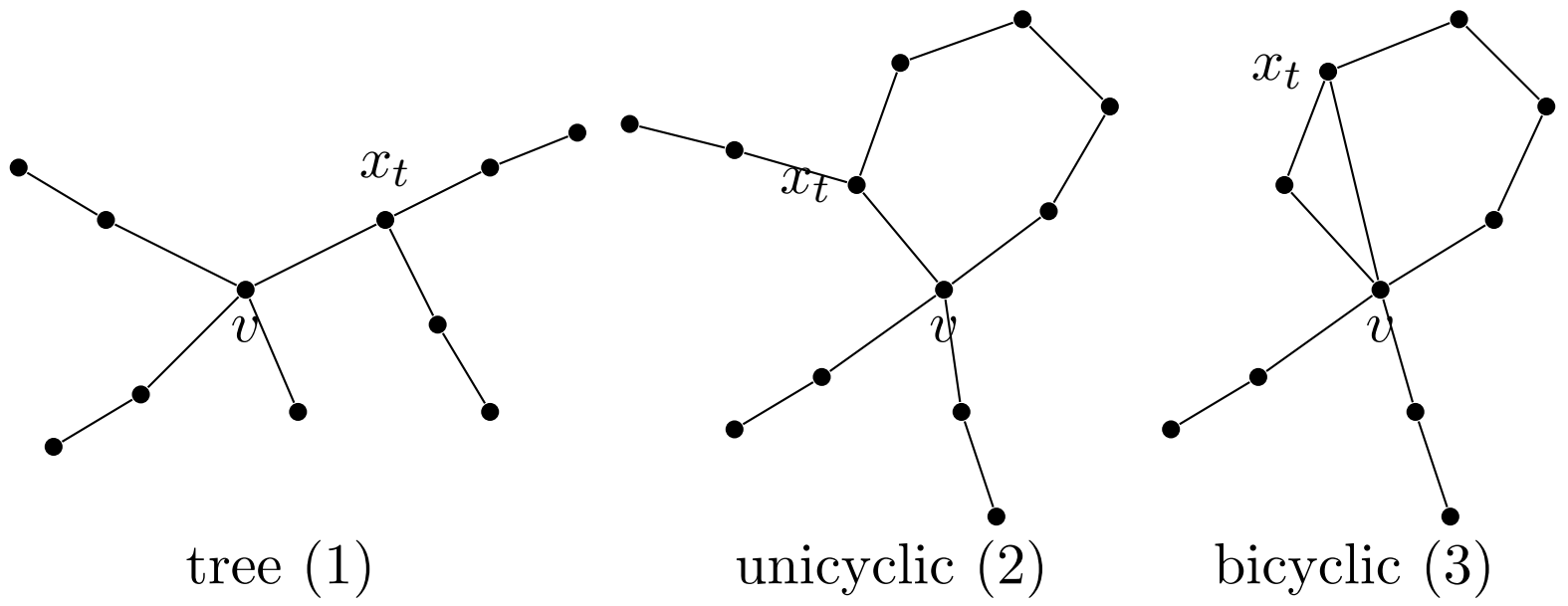

Figure \ref{fig:shapes} shows the three shapes. Parts (1) and (2) recover \cite[Theorem 1.1]{ANK1} and \cite[Theorem 0.1]{ANK2}; part (3)
and the bounds on the cycle rank and on the degrees are new (that two vertices of degree at least $4$ exclude a $d$-ordering is also observed in \cite{ANK3}). For binomial edge ideals
of unicyclic graphs in general see \cite{Sa}.

\begin{corollary}\label{cor:lineartype}
Let $G$ be a graph in which at most one component is not a path, and that component lies
in $\cD$. Then $J_G$ is of linear type.
\end{corollary}

\begin{proof}
By Theorems \ref{thm:components} and \ref{thm:classification}, $J_G$ is generated by a
$d$-sequence. Apply \cite[Theorem 3]{C1985}.
\end{proof}

The binomial edge ideal of every tree is of linear type \cite{ANK3}, and for the unicyclic
graphs in $\cD$ linear type is contained in \cite{ANK2}; for closed graphs see \cite{K}.
Not every unicyclic graph has a binomial edge ideal of linear type \cite{ANK3}. Since the
analytic spread of an ideal of linear type equals its minimal number of generators, for the
graphs of Corollary \ref{cor:lineartype} one has $\ell(J_G)=|E(G)|$; by Burch's inequality
\eqref{eq:burch} this gives $\inf_s\depth S/J_G^s\le 2n-|E(G)|$, with equality for
$d$-sequence forests and for cycles by Theorem \ref{thm:forest} and Corollary
\ref{cor:cyclepowers} below. For the
graphs of Corollary \ref{cor:bicyclic}(3), Corollary \ref{cor:lineartype} appears to be
new.

\section{Powers of binomial edge ideals}\label{sec:lcbei}

In this section we apply the preceding results to the powers of $J_G$ and prove the equality of ordinary and symbolic powers for $d$-sequence forests and for the graphs that become linear forests after the deletion of one edge.
Theorems \ref{thm:forest} and \ref{thm:Fe} below admit disconnected graphs, but only when
at most one component fails to be a path. Proposition \ref{prop:components} removes that
restriction and lets the known classes be combined. For example, the disjoint union of a tree with one vertex of degree $3$ and a cycle of
length at least $4$ satisfies $J_G^{(s)}=J_G^s$ for all $s$ by Proposition \ref{prop:components} and Theorems \ref{thm:forest} and \ref{thm:Fe}, but it is covered directly by neither theorem: two of its components are not paths, so by
Theorem \ref{thm:components} its edge binomials form a $d$-sequence in no order.

By Theorem \ref{thm:powers}, for a $d$-ordering $e_1,\dots,e_m$ of $G$ the associated
primes of all powers of $J_G$ are among those of the ideals $J_G+(J_{G_{k-1}}:f_{e_k})$.
We show that these are binomial edge ideals when $e_k$ joins two components of $G_{k-1}$.

\begin{lemma}\label{lem:colon}
Let $H$ be a graph on $[n]$ and let $e=\{a,b\}$ be a pair of vertices lying in different connected components of $H$. Let $H_e$ be the graph obtained from $H$ by joining all pairs of neighbours of $a$ and all pairs of neighbours of $b$. Then
\[
J_H:f_e=J_{H_e}.
\]
Consequently, if $G$ is a graph containing $H$ and $e$, then $J_G+(J_H:f_e)=J_\Gamma$,
where $\Gamma$ is obtained from $G$ by joining all pairs of vertices of $N_H(a)$ and all
pairs of vertices of $N_H(b)$.
\end{lemma}

\begin{proof}
By \cite[Theorem 3.7]{M14}, for an arbitrary graph $H$ and an edge $e=\{a,b\}\notin E(H)$ one has $J_H:f_e=J_{H_e}+I_{H,e}$, where $I_{H,e}$ is generated by certain polynomials attached to the paths from $a$ to $b$ in $H$. As $a$ and $b$ lie in different components of $H$, there are no such paths and $I_{H,e}=0$. The last assertion follows because $J_G+J_{H_e}$ is generated by the edge binomials of $\Gamma$.
\end{proof}

The next lemma describes $J_G$ locally at such a prime in the simplest case.

\begin{lemma}\label{lem:local}
Let $G$ be a graph on $[n]$ and $P=P(W,\beta)$ a prime containing $J_G$. For $w\in W$ put
$N_w=N_G(w)\setminus W$. Suppose that $W$ is the disjoint union of sets $W_2$ and $W_1$
such that
\begin{enumerate}
\item for $w\in W_2$ the set $N_w$ meets at least two blocks of $\beta$;
\item for $w\in W_1$ the set $N_w$ consists of one vertex $u_w$;
\item no edge of $G$ joins two vertices of $W_1$.
\end{enumerate}
Then $S_P/J_GS_P$ is a regular local ring. In particular $J_GS_P$ is a prime ideal
generated by a regular sequence.
\end{lemma}

\begin{proof}
Let $G'=G-W$ be the induced subgraph on $[n]\setminus W$, and let
$\p_0=\sum_CJ_{\widetilde{C}}$, the sum over the vertex sets $C$ of the components of $G'$. Put
\[
\mathfrak Q=\p_0+(x_w,y_w : w\in W_2)+(f_{wu_w} : w\in W_1);
\]
note that $\mathfrak Q\subseteq P$, and that $\mathfrak Q$ is in general smaller than $P$.

 \vskip 1mm
 \noindent
\textsc{Step 1: $J_{G'}S_P=\p_0S_P$.} The ideal $J_{G'}S$ is radical, and its minimal primes
are the extensions of the primes $P_{T'}(G')$, $T'\in\cC(G')$. Such a prime contains
$x_u$ for $u\in T'\subseteq[n]\setminus W$, while $x_u\notin P$. So the only minimal prime
of $J_{G'}S$ which can be contained in $P$ is $P_\emptyset(G')S=\p_0$, and
$\p_0\subseteq P$ because $J_{G'}\subseteq P$ forces each component of $G'$ to lie in one
block of $\beta$.

 \vskip 1mm
 \noindent
\textsc{Step 2: $J_GS_P=\mathfrak QS_P$.} Let $w\in W_2$, and let $u,u'\in N_w$ lie in
different blocks of $\beta$. Then
\[
x_wf_{uu'}=x_uf_{wu'}-x_{u'}f_{wu},~ y_wf_{uu'}=y_uf_{wu'}-y_{u'}f_{wu} ,
\]
and $f_{uu'}\notin P$. Hence $x_w,y_w\in J_GS_P$. Together with Step 1 this gives
$\mathfrak QS_P\subseteq J_GS_P$. Conversely let $e$ be an edge of $G$. If
$e\cap W=\emptyset$, then $f_e\in J_{G'}$. If $e$ contains a vertex $w\in W_2$, then
$f_e\in(x_w,y_w)$. Otherwise, by (3), $e=\{w,u\}$ with $w\in W_1$ and $u\notin W$, so
$u=u_w$ by (2).

 \vskip 1mm
 \noindent
\textsc{Step 3: $S_P/\mathfrak QS_P$ is regular.} Let $A$ be the quotient of the polynomial
ring in the variables $x_u,y_u$, $u\notin W$, by $\p_0$; it is the tensor product over $\K$
of the rings $A_C=\K[x_u,y_u:u\in C]/J_{\widetilde{C}}$, $C$ running through the components of $G'$. For each $C$ choose $u_C\in C$. In $A_C[x_{u_C}^{-1}]$ the relations $f_{u_Cu}=0$ express $y_u$ as $x_uy_{u_C}/x_{u_C}$ for $u\in C$, and $A_C[x_{u_C}^{-1}]$ is the Laurent polynomial ring $\K[x_{u_C}^{\pm1}]$ adjoined the algebraically independent elements $x_u$ ($u\in C\setminus\{u_C\}$) and $y_{u_C}$; indeed $\dim A_C=|C|+1$. Hence $A[x_{u_C}^{-1} : C]$ is a localization of a polynomial ring over $\K$. Then
\[
S/\mathfrak Q=A[x_w,y_w : w\in W_1]/(x_wy_{u_w}-x_{u_w}y_w : w\in W_1).
\]
After inverting in addition the elements $x_{u_w}$, $w\in W_1$, the relations express
$y_w$ in terms of $x_w$, and we obtain a polynomial ring in the variables $x_w$,
$w\in W_1$, over a localization of $A[x_{u_C}^{-1}:C]$, that is, a localization of a polynomial ring over $\K$. None of the inverted elements lies in $P$, because $P$ contains no variable $x_u$ with $u\notin W$. Hence $S_P/\mathfrak QS_P$ is a localization of a polynomial ring over $\K$ at a prime ideal, and so it is a regular local
ring. As $S_P$ is regular, the kernel $\mathfrak QS_P=J_GS_P$ of the surjection onto a
regular local ring is generated by part of a regular system of parameters.
\end{proof}

By Theorems \ref{thm:components} and \ref{thm:classification} and Corollary
\ref{cor:bicyclic}(1), the edge binomials of a forest $G$ form a $d$-sequence in some
order if and only if all components of $G$ are paths except possibly one, and this
component $G_0$ has a vertex $v$ such that every branch of $G_0$ at $v$ is a path attached
to $v$ at an end, except possibly one branch $x_1,\dots,x_p$ which is attached to $v$ at
an interior vertex $x_t$, $1<t<p$. Equivalently, $G_0$ has at most two vertices of degree
at least $3$, and if there are two, they are adjacent and one of them has degree $3$. We
call such a forest a \emph{$d$-sequence forest}. For trees this description is due to
\cite{ANK1}.

\begin{theorem}\label{thm:forest}
Let $G$ be a $d$-sequence forest on $[n]$ with $c$ connected components. Then for all
$s\ge1$
\begin{gather*}
\Ass(S/J_G^s)=\Min(J_G),~ J_G^{(s)}=J_G^s=\bigcap_{T\in\cC(G)}P_T(G)^s,\\
\depth S/J_G^s=n+c .
\end{gather*}
\end{theorem}

\begin{proof}
If $G$ is a linear forest, then $J_G$ is generated by a regular sequence, the modules
$J_G^s/J_G^{s+1}$ are free over the Cohen--Macaulay ring $S/J_G$ of dimension $n+c$, and
all statements follow. Otherwise let $G_0$ and $v$ be as above. Let $q_1,\dots,q_r$ be the
neighbours of $v$ which are ends of their branches, and let $x_t$ be the remaining
neighbour of $v$, if there is one; we refer to this as the \emph{exceptional case}. Let
$F$ be the linear forest obtained from $G$ by deleting the edges at $v$. We order the
edges of $G$ as follows: first the edges of $F$, then $vq_1,\dots,vq_r$, and finally
$vx_t$ in the exceptional case. As in the proof of Theorem \ref{thm:classification},
this is a $d$-ordering: the steps in $F$ are admissible by Proposition \ref{prop:LF}, the
steps $vq_j$ by Lemma \ref{lem:star}, and the last edge is always admissible.

 Let $e_k$ be the $k$-th edge, $H=G_{k-1}$ and
$U_k=J_H:f_{e_k}$. If $e_k\in E(F)$, then $U_k=J_H$ and $J_G+U_k=J_G$. Let $e_k=vq_j$.
Then $v$ and $q_j$ lie in different components of $H$, the vertex $q_j$ has at most one
neighbour in $H$, and $N_H(v)=\{q_1,\dots,q_{j-1}\}$. If $e_k=vx_t$, then $v$ and $x_t$
lie in different components of $H$, $N_H(v)=\{q_1,\dots,q_r\}$ and
$N_H(x_t)=\{x_{t-1},x_{t+1}\}$. By Lemma \ref{lem:colon}, in all cases
\[
J_G+U_k=J_\Gamma ,
\]
where $\Gamma$ is a graph of the following form: $\Gamma$ is obtained from $G$ by joining
all pairs of vertices of a set $A\subseteq\{q_1,\dots,q_r\}$ and, possibly, in the
exceptional case, by adding the edge $\{x_{t-1},x_{t+1}\}$. Let $\Gamma$ be such a graph. Note that $\Gamma$ is a block graph with $c$ components.

 Since $J_\Gamma$ is radical, its associated primes are the
primes $P=P_T(\Gamma)$, $T\in\cC(\Gamma)$. We claim that $J_GS_P$ is generated by a
regular sequence for each of them. By Lemma \ref{lem:local}, applied to $W=T$ and
$\beta=\comp(\Gamma-T)$, it is enough to show that every $w\in T$ satisfies condition (1)
or (2) of that lemma, and that the vertices satisfying only (2) are pairwise non-adjacent
in $G$. Let $w\in T$. By \eqref{eq:cutset}, $N_\Gamma(w)\setminus T$ meets at least two
components of $\Gamma-T$.

(a) If $w$ is not an end of an edge of $E(\Gamma)\setminus E(G)$, then
$N_G(w)=N_\Gamma(w)$, and (1) holds. This applies in particular to $w=v$ and $w=x_t$.

(b) Let $w=q_a\in A$, where $|A|\ge2$. Then $N_\Gamma(w)$ consists of the clique
$(A\setminus\{w\})\cup\{v\}$ of $\Gamma$ and of the second neighbour $w'$ of $q_a$ in $G$,
if it exists. The vertices of a clique outside $T$ lie in one component of $\Gamma-T$, and $N_\Gamma(w)\setminus T$ meets two components. So
$w'$ exists, $w'\notin T$, and $w'$ lies in a component of $\Gamma-T$ which does not meet
$A\cup\{v\}$ (and $(A\cup\{v\})\setminus\{w\}$ is not contained in $T$). If $v\notin T$, then $v,w'\in N_G(w)\setminus T$ lie in different blocks of
$\beta$, and (1) holds. If $v\in T$, then $N_G(w)\setminus T=\{w'\}$, and (2) holds.

(c) Let $w=x_{t-1}$, where $\{x_{t-1},x_{t+1}\}\in E(\Gamma)$; the case $w=x_{t+1}$ is
symmetric. Then $N_\Gamma(w)$ consists of the adjacent vertices $x_t,x_{t+1}$ and of
$x_{t-2}$, if $t\ge3$. So $t\ge3$, $x_{t-2}\notin T$, and $x_{t-2}$ lies in a component of
$\Gamma-T$ not containing $x_t$ or $x_{t+1}$. If $x_t\notin T$, then
$x_{t-2},x_t\in N_G(w)\setminus T$ lie in different blocks of $\beta$, and (1) holds. If
$x_t\in T$, then $N_G(w)\setminus T=\{x_{t-2}\}$, and (2) holds.

Let $W_1$ be the set of vertices $w\in T$ for which only (2) holds, and $W_2=T\setminus W_1$.
The set $W_1$ is contained in $A\cup\{x_{t-1},x_{t+1}\}$, and no two of these
vertices are adjacent in the forest $G$: the vertices of $A$ are neighbours of $v$, the
vertices $x_{t-1},x_{t+1}$ are neighbours of $x_t$, and they lie in different branches at
$v$ than the vertices of $A$. So condition (3) of Lemma \ref{lem:local} holds for
$W=W_1\sqcup W_2$, and this proves the claim.

 By the claim and Corollary \ref{cor:symbolic},
$\Ass(S/J_G^s)=\Min(J_G)$ and $J_G^{(s)}=J_G^s$ for all $s$, and the formula for the
symbolic powers is \eqref{eq:symbolicbei}. For a block graph $\Gamma$ on $[n]$ with $c$
components, $\depth S/J_\Gamma=n+c$ by \cite[Theorem 1.1]{EHH}, applied to each component; this applies to $G$ and to the
graphs $\Gamma$ above. Hence $\depth S/J_G^s\ge n+c$ by Theorem \ref{thm:powers}(2). On
the other hand $P_\emptyset(G)$ is a minimal prime of $J_G$ of height $n-c$, so
$\depth S/J_G^s\le\dim S/P_\emptyset(G)=n+c$.
\end{proof}

\begin{remark}\label{rem:forest}
(a) The proof makes Theorem \ref{thm:powers}(1) explicit: for a $d$-sequence forest $G$
the candidates for embedded primes of the powers of $J_G$ are the primes $P_T(\Gamma)$,
where $\Gamma$ runs through the graphs $G+K_{\{q_1,\dots,q_{j-1}\}}$, $3\le j\le r$, and,
in the exceptional case, the graph $G+K_{\{q_1,\dots,q_r\}}+\{x_{t-1},x_{t+1}\}$. Many of
these primes are not minimal over $J_G$; the point is that $J_G$ is a complete
intersection at all of them. For a star $K_{1,r}$ with centre $v$ the graphs $\Gamma$ are
the stars with a clique added on the first $j-1$ leaves, $3\le j\le r$, and one recovers
the equality $J_G^{(s)}=J_G^s$ of \cite[Theorem~4.3]{Oh2}.

(b) A tree with exactly one vertex $v$ of degree at least $3$ is a $d$-sequence forest,
whatever the lengths of its legs. Such a tree is a caterpillar only if at most two of its
legs have length greater than $1$. If at least three of its legs have length at least $3$,
it is not a generalized caterpillar graph in the sense of \cite{JBR} either: in such a
graph every vertex lies at distance at most $2$ from the central path of the underlying
caterpillar, whereas a path can meet at most two of the legs. Nor is it a pendant cliques
graph in the sense of \cite{JBR2}, which is obtained from a path by attaching complete
graphs at pairwise distinct vertices: a third leg at $v$ would have to be one of the
attached cliques and hence of length at most $1$. So Theorem \ref{thm:forest} is covered
neither by \cite{JBR} nor by \cite{JBR2}.

(c) For a $d$-sequence forest the depth of $S/J_G^s$ does not depend on $s$, although
$S/J_G$ is Cohen--Macaulay only if $G$ is a linear forest: the dimension of $S/J_G$ is
larger than $n+c$ as soon as $G$ has a vertex of degree at least $3$.

(d) The constant value $n+c=2n-|E(G)|=\dim S-\mu(J_G)$ of the depth is forced by linear
type: by Corollary \ref{cor:lineartype} and Burch's inequality \eqref{eq:burch},
$\inf_s\depth S/J_G^s\le\dim S-\ell(J_G)=\dim S-\mu(J_G)$, and Theorem \ref{thm:forest}
shows that this bound is attained from $s=1$ on. In the terminology of the literature on
depth functions, the depth of $S/J_G^s$ stabilizes at $s=1$, so that $\operatorname{dstab}(J_G)=1$,
and $\lim_s\depth S/J_G^s=\dim S-\ell(J_G)$, that is, Brodmann's upper bound
$\lim_s\depth S/J_G^s\le\dim S-\ell(J_G)$ is an equality. This ties Theorems \ref{thmC} and
\ref{thmF} together.
\end{remark}

We now study the graphs $G$ such that $G-e$ is a linear forest for some edge $e$. If the
edges of $G-e$ are taken first and $e$ last, we are in the situation of Section
\ref{sec:powers} (almost complete intersections), and by Theorem \ref{thm:aci} everything depends on the primes of height
$|E(G)|$ at which $J_G$ is not a complete intersection. The main step is to show that
there are none.

\begin{lemma}\label{lem:keylocal}
Let $F$ be a linear forest on $[n]$ with $c$ components, $e=\{a,b\}$ a pair of vertices
not forming an edge of $F$, $G=F+e$ and $m=|E(G)|=n-c+1$. Let $P$ be a prime of $S$ of
height $m$ which contains $J_G$ and is not a minimal prime of $J_G$. Then $J_GS_P$ is
generated by a regular sequence.
\end{lemma}

\begin{proof}
By Proposition
\ref{lem:membership}, for $T\in\cC(F)$,
\begin{equation}\label{eq:contain}
P_T(F)\subseteq P(W,\beta)\iff
\begin{array}{l}T\subseteq W\text{ and every component of } F-T\\
\text{meets at most one block of } \beta .\end{array}
\end{equation}
By Proposition \ref{prop:LF}, every $T\in\cC(F)$ is an independent set of interior vertices,
$c_F(T)=|T|+c$ and $\height P_T(F)=m-1$. Recall that $e$ merges at $T\in\cC(F)$ if and only
if $a,b\notin T$ and either $e$ joins two components of $F$ or $T$ meets the open segment
$(a,b)$ of the path containing $a,b$; see \eqref{eq:star}.

 \vskip 1mm
 \noindent
\textsc{Step 1.} The minimal primes of $J_G$ of height $m-1$ are exactly the $P_T(F)$,
$T\in\cC(F)$, at which $e$ does not merge. Indeed such a prime contains $J_F$, so it is a
minimal prime of the unmixed ideal $J_F$, and it contains $f_e$; conversely $P_T(F)$
contains $J_G$ if $f_e\in P_T(F)$, and has height $m-1\le\height J_G$.

 \vskip 1mm
 \noindent
\textsc{Step 2.} Since $P$ has height $m$ and is not minimal, $\height J_GS_P=m-1$, and as
$J_G$ is radical, $J_GS_P$ is the intersection of the minimal primes of $J_G$ of height
$m-1$ contained in $P$. If there is only one, $Q$ say, then $J_GS_P=QS_P$, and this is a
complete intersection: $S/Q$ is a tensor product of a polynomial ring and of rings
$\K[x_i,y_i:i\in B]/J_{\widetilde{B}}$, whose only singular point is the irrelevant ideal, and $P/Q$
has height $1$, so it cannot contain all variables of a block $B$ with $|B|\ge2$. Inverting,
for each such block, a variable of $B$ not in $P$ makes the factor a localization of a
polynomial ring, exactly as in Step 3 of the proof of Lemma \ref{lem:local}; hence $S_P/QS_P$ is regular
and $QS_P$ is generated by part of a regular system of parameters.

\vskip 1mm
 \noindent
\textsc{Step 3.} Suppose that $J_GS_P$ is not a complete intersection. Then $P$ contains
$U=J_F:f_e$; otherwise $f_e\in J_FS_P$ and $J_GS_P=J_FS_P$. As $J_F$ is radical, $U$ is the
intersection of the $P_{T'}(F)$ at which $e$ merges. So $P$ contains $P_{T'}(F)$ with $e$
merging at $T'$, and, by Step 1, $P_T(F)$ with $e$ not merging at $T$. Let $W$ be the set
of vertices $w$ with $x_w,y_w\in P$, so $T\cup T'\subseteq W$. Let $\beta$ be the
partition of $[n]\setminus W$ into the components of the graph in which two vertices are
joined if they lie in the same component of $F-T$ or of $F-T'$. Then $P$ contains the
corresponding edge binomials, and since $P$ contains no pair $x_u,y_u$ with $u\notin W$,
the minimal prime of these binomials contained in $P$ is $P_\emptyset$ of that graph.
Hence $P\supseteq P(W,\beta)$ and
\[
m=\height P\ge n+|W|-|\beta| .
\]
Let $\beta_T$ be the set partition of $[n]\setminus W$ whose blocks are the non-empty sets $D\setminus W$, $D\in\comp(F-T)$; that is, two vertices of $[n]\setminus W$ lie in the same block of $\beta_T$ if and only if they lie in the same component of $F-T$. (A block $D\setminus W$ need not be connected in $F$, since $W$ may contain interior vertices of $D$ not in $T$.) Define
$\beta_{T'}$ similarly. Then $|\beta_T|\le c_F(T)=|T|+c$, and $\beta$ is coarser than both $\beta_T$ and $\beta_{T'}$, so
$|W|+c-1\le|\beta|\le\min\{|\beta_T|,|\beta_{T'}|\}\le\min\{|T|,|T'|\}+c$. On the other hand $T\ne T'$
and $T\cup T'\subseteq W$ give $|W|\ge|T\cup T'|\ge\min\{|T|,|T'|\}+1$. Hence all these inequalities are equalities: $W=T\cup T'$, $|\beta|=\min\{|\beta_T|,|\beta_{T'}|\}=\min\{|T|,|T'|\}+c$, so that $\beta$ coincides with $\beta_T$ or with $\beta_{T'}$, whichever has the smaller number of blocks; and $P=P(W,\beta)$, because $P$ contains the prime $P(W,\beta)$ of the same height $m$. Consequently one
of the following holds:
\begin{enumerate}
\item[(i)] $T'=T\cup\{s'\}$, $W=T'$, $\beta=\beta_T$;
\item[(ii)] $T=T'\cup\{s\}$, $W=T$, $\beta=\beta_{T'}$;
\item[(iii)] $T=T_0\cup\{s\}$, $T'=T_0\cup\{s'\}$, $W=T_0\cup\{s,s'\}$,
$\beta=\beta_T=\beta_{T'}$.
\end{enumerate}
In case (iii) the vertices $s$ and $s'$ are adjacent. Indeed, $s$ splits the component $D$
of $F-T_0$ containing it into two non-empty parts. If $s'\notin D$, then $D\setminus\{s\}$
is one block of $\beta_{T'}$ but meets two blocks of $\beta_T$. If $s'\in D$ and some vertex
of $D$ lies strictly between $s$ and $s'$, then this vertex and the part of $D$ beyond $s$
lie in one block of $\beta_{T'}$ but in different blocks of $\beta_T$.

We use repeatedly: if $t\in W$ is interior, $T''\subseteq W$, $t\notin T''$, and the two
neighbours of $t$ lie outside $W$ in different blocks of $\beta$, then
$P_{T''}(F)\not\subseteq P$ by \eqref{eq:contain}. We show that in each case $P$ contains
only one minimal prime of $J_G$, which contradicts Step 2.

 \vskip 1mm
 \noindent
\textsc{Case (i).} As $e$ merges at $T'\supseteq T$ but not at $T$, $e$ is a chord, $a,b\notin T'$,
$T$ does not meet $(a,b)$, and $s'\in(a,b)$. Let $P_{T''}(F)\subseteq P$ be a minimal prime
of $J_G$. Then $T''\subseteq W$. If $s'\in T''$, then $e$ merges at $T''$. If
$t\in T\setminus T''$, the neighbours of $t$ are not in $W$, as $T'$ is independent, and lie
in different blocks of $\beta_T$. Hence $T''=T$.

\vskip 1mm
 \noindent
\textsc{Case (ii).} If $s\notin\{a,b\}$, then $a,b\notin T$, and as $e$ does not merge at $T$, $e$ is
a chord and $T\cap(a,b)=\emptyset$; then $e$ would not merge at $T'$ either. So
$s\in\{a,b\}$. Let $P_{T''}(F)\subseteq P$ be a minimal prime of $J_G$. If
$t\in T'\setminus T''$, the neighbours of $t$ are not in $W=T$, as $T$ is independent, and
lie in different blocks of $\beta_{T'}$. So $T'\subseteq T''\subseteq T$, and $T''\ne T'$
because $e$ merges at $T'$. Hence $T''=T$.

\vskip 1mm
 \noindent
\textsc{Case (iii).} As $e$ merges at $T'$, we have $a,b\notin T'$. If $s\notin\{a,b\}$, then $e$ is a
chord, $T\cap(a,b)=\emptyset$ and $s'\in(a,b)$; but then $s$, being adjacent to $s'$, lies in
$(a,b)\cup\{a,b\}$, a contradiction. So $s\in\{a,b\}$. Here $\beta$ is the partition into
the components of $F-W$, since $s'$ is an end of its component of $F-T$. Let
$P_{T''}(F)\subseteq P$ be a minimal prime of $J_G$. As before $T_0\subseteq T''$. If
$s,s'\notin T''$, then the component of $F-T''$ containing $s,s'$ also contains the other
neighbour $x$ of $s$ and the other neighbour $y$ of $s'$; these are not in $W$, as $T$ and
$T'$ are independent, and they lie in different components of $F-W$. So $T''$ is one of
$T$, $T'$, $W$. But $W$ is not independent, and $e$ merges at $T'$. Hence $T''=T$.
\end{proof}

\begin{theorem}\label{thm:Fe}
Let $G$ be a graph on $[n]$ with an edge $e$ such that $F=G-e$ is a linear forest with $c$
components. Then $J_GS_P$ is generated by a regular sequence for every prime
$P\supseteq J_G$ of height $|E(G)|$ which is not minimal over $J_G$, and for all $s\ge1$
\begin{gather*}
\Ass(S/J_G^s)=\Min(J_G),~ J_G^{(s)}=J_G^s=\bigcap_{T\in\cC(G)}P_T(G)^s,\\
\depth S/J_G^s\ge\min\{\depth S/J_G,\ n+c-1\}.
\end{gather*}
\end{theorem}

\begin{proof}
If $F$ has no edges, then $J_G$ is a principal prime ideal and there is nothing to prove.
Otherwise order the edges of $G$ with the edges of $F$ first and $e$ last, and let
$m=|E(G)|\ge2$. The edge binomials of $F$ form a regular sequence (Proposition
\ref{prop:LF}) and the last edge is always admissible, so this is a $d$-ordering by
Theorem \ref{thm:criterion}. Thus the hypotheses of Theorem \ref{thm:aci} are satisfied
with $R=S$, $\q=J_F$, $a=f_e$ and the radical ideal $I=J_G$. By Lemma \ref{lem:keylocal},
$\mathcal A(J_G)=\emptyset$. Now Theorem \ref{thm:aci} and \eqref{eq:symbolicbei} give the
statements on associated primes and symbolic powers. For the depth, $U_k=\q_k$ for $k<m$,
so Theorem \ref{thm:powers}(2) and Lemma \ref{lem:laststep} give
$\depth S/J_G^s\ge\min\{\depth S/J_G,\ \depth S/J_F-1\}$, and $\dim S/J_F=n+c$.
\end{proof}

By Theorem \ref{thm:aci}(4), for these graphs the complete intersection property of Lemma
\ref{lem:keylocal} is not only sufficient but also necessary for $J_G^{(2)}=J_G^2$; so the
lemma cannot be avoided.

The graphs to which Theorem \ref{thm:Fe} applies are easy to describe.

\begin{lemma}\label{lem:Fefamily}
Let $G$ be a connected graph and $e$ an edge such that $G-e$ is a linear forest. Then $G$
is obtained from two disjoint paths by joining them with an edge, or $G$ is a cycle with
two pendant paths, possibly trivial, attached at the two ends of one of its edges.
Conversely, every such graph has an edge whose deletion leaves a linear forest.
\end{lemma}

\begin{proof}
Write $F=G-e$ and $e=\{a,b\}$. Since $G$ is connected and $F$ arises from $G$ by deleting
a single edge, $F$ has at most two components, and if it has two then $a$ and $b$ lie in
different ones. In that case $F$ is a disjoint union of two paths joined by $e$. If $F$ is
a single path $p_1,\dots,p_n$, then $e$ is a chord, say $e=\{p_\alpha,p_\beta\}$ with
$\alpha+2\le\beta$; then $p_\alpha,p_{\alpha+1},\dots,p_\beta$ together with $e$ is a
cycle, $e$ is one of its edges, and $p_1,\dots,p_\alpha$ and $p_\beta,\dots,p_n$ are
pendant paths attached at the two ends $p_\alpha$ and $p_\beta$ of $e$. The converse is clear: delete the edge joining the
two paths, respectively the edge of the cycle at whose ends the pendant paths are
attached.
\end{proof}

If $G$ is not connected, the hypothesis of Theorem \ref{thm:Fe} forces every component
other than the one containing $e$ to be a path.

\begin{corollary}\label{cor:cyclepowers}
Let $G$ be a cycle of length $n\ge4$. Then $J_G^{(s)}=J_G^s$
\footnote{The equality $J_{C_n}^{(s)} = J_{C_n}^s$ for all $s$ has been obtained independently by Arvind Kumar (unpublished; personal communication to A. V. Jayanthan), as announced by A. V. Jayanthan in his lecture at the conference Recent Trends in Commutative Algebra 2026 (Platinum Jubilee Conference, IIT Kharagpur, 2026).
}
and $\depth S/J_G^s=n$ for all
$s\ge1$.
\end{corollary}

\begin{proof}
The first statement is Theorem \ref{thm:Fe}. For the depth, note that $\dim S/J_G=n+1$, the maximum of $\dim S/P_T(G)=n-|T|+c_G(T)$ over $T\in\cC(G)$ being attained at $T=\emptyset$. By \cite[Theorem~4.5]{Za} the ring $S/J_G$ is approximately Cohen--Macaulay, so $\depth S/J_G\geq\dim S/J_G-1=n$ (see also \cite{ZZ} for the Betti numbers of $J_G$). As $c=1$, Theorem \ref{thm:Fe} gives $\depth S/J_G^s\ge n$ for all $s$. On the other hand, if $T$ consists of two non-adjacent vertices of $G$, then $T\in\cC(G)$ and $c_G(T)=2$, so $P=P_T(G)$ is a minimal prime of $J_G$ of
height $n$, and $\depth S/J_G^s\le\dim S/P=n$.
\end{proof}

The restriction $n\ge4$ in the depth statement is necessary: for the triangle $C_3$ the
ideal $J_{C_3}$ is the ideal of maximal minors of a generic $2\times3$ matrix, \cite[Example~5.5(a)]{Br} gives $\depth S/J_{C_3}=4$ and $\depth S/J_{C_3}^s=3$ for all $s\ge2$; the equality
$J_{C_3}^{(s)}=J_{C_3}^s$ is of course covered by Theorem \ref{thm:Fe}, and also by \cite{EH},
since $C_3$ is closed.

\begin{corollary}\label{cor:net}
If a graph $G$ contains an induced net, then $J_G^{(s)}\ne J_G^s$ for every $s\ge2$.
\end{corollary}

\begin{proof}
The net $N$ is a block graph in which every vertex lies in at most two maximal cliques, so
$S/J_N$ is Cohen--Macaulay \cite[Theorem 1.1]{EHH}. As $N$ is not net-free,
\cite[Theorem 4.1]{ERT} shows that $J_N^{(s)}\ne J_N^s$ for every $s\ge2$. Now apply Lemma
\ref{lem:induced}.
\end{proof}

\begin{corollary}\label{cor:aci}
Let $G$ be a graph such that $J_G$ is an almost complete intersection. The following are
equivalent:
\begin{enumerate}
\item $J_G^{(2)}=J_G^2$;
\item $J_G^{(s)}=J_G^s$ for some $s\ge2$;
\item $J_G^{(s)}=J_G^s$ for all $s\ge1$;
\item $G$ is net-free;
\item $G-e$ is a linear forest for some edge $e$.
\end{enumerate}
\end{corollary}

\begin{proof}
As $\mu(J_G)$ and $\height J_G$ are additive over the components of $G$, and the binomial
edge ideal of a connected graph is a complete intersection only for a path
(Proposition \ref{prop:LF}), exactly one component $H$ of $G$ is not a path, and $J_H$ is an
almost complete intersection. By \cite[Theorems 4.3 and 4.4]{JKS1}, $H$ is obtained by adding an edge between two
vertices of two paths, or between two vertices of a path, or $H$ is a triangle with a path
(possibly empty) attached at each vertex. In the first two cases, and in the third when one
of the attached paths is empty, $H$ has an edge $e$ such that $H-e$ is a linear forest, and
since all other components of $G$ are paths, $G-e$ is a linear forest, so (5) holds; in the
remaining case $G$ contains an induced net. A graph as in (5) has at most two vertices of degree at least $3$ and so is net-free.
Hence (4)$\Leftrightarrow$(5), and the corollary follows from Theorem \ref{thm:Fe} and
Corollary \ref{cor:net}.
\end{proof}

\begin{remark}\label{rem:powers}
(a) Corollary \ref{cor:aci} answers \cite[Question 5.6]{ERT} for graphs whose binomial
edge ideal is an almost complete intersection: for these graphs net-freeness is
equivalent to $J_G^{(s)}=J_G^s$ for all $s$, and $J_G^{(2)}=J_G^2$ already implies it. In the proof the implications (1)$\Rightarrow$(4) and (2)$\Rightarrow$(4) were obtained from Corollary \ref{cor:net}. Alternatively, (1)$\Rightarrow$(3) and (2)$\Rightarrow$(3) follow from Theorem \ref{thm:aci}(4)(c),(d), and (3)$\Rightarrow$(4) from Theorem \ref{thm:containment}(2) with $k=1$ (Remark \ref{rem:monomial}(a)); this proves the corollary without recourse to \cite{ERT}. By Remark \ref{rem:monomial}(b), the implication $J_G^{(2)}=J_G^2\Rightarrow J_G^{(s)}=J_G^s$ for all $s$ is special to almost complete intersections: it fails for the whisker graph of the $5$-cycle. By Lemma
\ref{lem:induced} and Proposition \ref{prop:components}, the class of graphs with
$J_G^{(s)}=J_G^s$ for all $s$ is closed under taking induced subgraphs and under disjoint
unions, so it is determined by its connected members and is characterized by a set of
connected forbidden induced subgraphs. By Corollary \ref{cor:net} the net is one of them,
and it is not the only one; see Remark \ref{rem:monomial}(b).

(b) In Corollary \ref{cor:cyclepowers} the depth of $S/J_G^s$ is $2n-|E(G)|$, the dimension
of $S$ minus the number of generators of $J_G$, for all $s$. This is the largest value
compatible with $J_G$ having a minimal prime of height $|E(G)|$, since the depth of $S/J_G^s$ is bounded above by $\dim S/P$ for every $P\in\Ass(S/J_G^s)$.

(c) Every graph in $\cD$ is net-free. For the unicyclic and bicyclic graphs in $\cD$ which
are not of the form in Theorem \ref{thm:Fe}, the last one or two edges of the $d$-ordering
of Theorem \ref{thm:classification} join two vertices of the same component, so that
neither Lemma \ref{lem:colon} nor Theorem \ref{thm:aci} applies to them. By Corollary
\ref{cor:noobstruction} below, Theorem \ref{thm:containment} gives no obstruction for them
either.
\end{remark}

\section{Local monomial structure and the containment problem}\label{sec:monomial}

In this section $G$ is an arbitrary graph on $[n]$. We show that at suitable primes the binomial edge ideal $J_G$ is, up to a regular sequence, the monomial edge ideal of a graph (Theorem \ref{thm:monomial}), and we draw the consequences for the containment problem. In this section the letter $m$ no longer denotes $|E(G)|$; it is used for the number of vertices of a clique or of a subgraph of a contact graph. The following notion is central to this section.

\begin{definition}\label{def:anchored}
A set $W\subseteq[n]$ is \emph{anchored} (in $G$) if every $w\in W$ has a neighbour
outside $W$ and all neighbours of $w$ outside $W$ lie in the same connected component
$C_w$ of $G-W$. The \emph{contact graph} $H_W$ of an anchored set $W$ is the graph on the
vertex set $W$ whose edges are the edges $\{w,w'\}$ of $G$ with $w,w'\in W$ and
$C_w\ne C_{w'}$.
\end{definition}

For example, in the whisker graph $H^*$ the set $W=V(H)$ is anchored, the only neighbour of $w\in W$ outside $W$ being $u_w$, and its contact graph is $H$ itself; see Corollary \ref{cor:whisker}.

\begin{theorem}\label{thm:monomial}
Let $W$ be an anchored set of $G$, $P=P_W(G)$, and for each $w\in W$ choose a neighbour
$u_w\notin W$ of $w$ and put $\ell_w=f_{wu_w}$. Let $\p_0=\sum_CJ_{\widetilde{C}}$, the sum over the
vertex sets $C$ of the components of $G-W$, and $h=n-|W|-c_G(W)$.
\begin{enumerate}
\item The ideal $\p_0S_P$ is generated by $h$ elements $g_1,\dots,g_h$, and
\[
g_1,\dots,g_h,~ \ell_w\ (w\in W),~ x_w\ (w\in W)
\]
is a regular system of parameters of the regular local ring $S_P$.
\item $J_GS_P=(g_1,\dots,g_h)+(\ell_w : w\in W)+(x_wx_{w'} : \{w,w'\}\in E(H_W))$.
\end{enumerate}
\end{theorem}

\begin{proof}
(1) We have $P=\p_0+(x_w,y_w : w\in W)$ and $\dim S_P=\height P=h+2|W|$; here $\p_0=P(\emptyset,\comp(G-W))$ in the variables of the vertices outside $W$ is a prime ideal of height $h$ by \eqref{eq:PWbeta}, and $S/\p_0$ is a Cohen--Macaulay domain, so that $\dim S_P/\p_0S_P=\height P-\height\p_0=2|W|$. As in Step 3 of
the proof of Lemma \ref{lem:local}, $S/\p_0$ is a polynomial ring in the variables
$x_w,y_w$, $w\in W$, over the ring $A$ considered there, and $A$ becomes a localization of a polynomial ring over $\K$ after inverting one variable $x_{u_C}$ from each component $C$ of $G-W$; these variables are not in $P$, since
$P$ contains no variable $x_u,y_u$ with $u\notin W$. Hence $S_P/\p_0S_P$ is a regular
local ring of dimension $2|W|$, the ideal $\p_0S_P$ is generated by $h$ elements which are
part of a regular system of parameters, and the elements $x_w,y_w$, $w\in W$, complete
it. Finally $\ell_w=x_wy_{u_w}-x_{u_w}y_w$ and $x_{u_w}$ is a unit of $S_P$, so
$(x_w,\ell_w)S_P=(x_w,y_w)S_P$.

(2) We consider the edge binomials of $G$ one by one.

(i) The edges of $G-W$ generate $J_{G-W}S_P=\p_0S_P$, by Step 1 of the proof of Lemma
\ref{lem:local}.

(ii) Let $\{w,u\}$ be an edge with $w\in W$ and $u\notin W$, and put $u'=u_w$. Then
\[
x_{u'}f_{wu}-x_uf_{wu'}=x_wf_{u'u} .
\]
As $W$ is anchored, $u$ and $u'$ lie in the same component $C_w$ of $G-W$, so
$f_{u'u}\in\p_0$. Since $x_{u'}$ is a unit, $f_{wu}\in(\ell_w)+\p_0S_P$; and
$\ell_w=f_{wu_w}\in J_G$.

(iii) Let $\{w,w'\}$ be an edge with $w,w'\in W$, and put $u=u_w$, $u'=u_{w'}$. A direct
computation gives
\begin{equation}\label{eq:monomialization}
x_ux_{u'}f_{ww'}=x_wx_{w'}f_{uu'}-x_ux_w\ell_{w'}+x_{u'}x_{w'}\ell_w .
\end{equation}
Here $x_ux_{u'}$ is a unit of $S_P$. If $C_w\ne C_{w'}$, then $f_{uu'}\notin P$ is a unit
as well, so modulo $(\ell_w,\ell_{w'})$ the binomial $f_{ww'}$ and the monomial
$x_wx_{w'}$ differ by a unit. If $C_w=C_{w'}$, then $f_{uu'}\in\p_0$ and
$f_{ww'}\in(\ell_w,\ell_{w'})+\p_0S_P$.

By (i)--(iii) the two sides of (2) contain each other.
\end{proof}

So at the prime $P_W(G)$ the binomial edge ideal of $G$ is the sum of a complete
intersection and the monomial edge ideal of the contact graph, in independent
parameters. Geometrically: near a general point of $V(P_W(G))$ the vector $(x_w,y_w)$ is
forced to be a multiple $t_w(x_{u_w},y_{u_w})$ of a non-zero vector, and for adjacent
$w,w'$ whose anchors are not proportional the remaining equation is $t_wt_{w'}=0$.

\begin{theorem}\label{thm:containment}
Let $W$ be an anchored set of $G$ with contact graph $H_W$, and let $s,r\ge1$.
\begin{enumerate}
\item If $I(H_W)^{(s)}\not\subseteq I(H_W)^r$, then $J_G^{(s)}\not\subseteq J_G^r$.
Consequently $\rho(J_G)\ge\rho(I(H_W))$.
\item If $H_W$ contains an odd cycle of length $2k+1$, then $J_G^{(s)}\ne J_G^s$ for all
$s\ge k+1$.
\end{enumerate}
\end{theorem}

\begin{proof}
We use the notation of Theorem \ref{thm:monomial}, and put
\[
R=S_P,~\mathfrak g=(g_1,\dots,g_h)+(\ell_w : w\in W),~\bar R=R/\mathfrak g .
\]
Then $\bar R$
is a regular local ring, and the images $\bar x_w$ of the $x_w$, $w\in W$, form a regular
system of parameters of $\bar R$. For a monomial $M\in B$ we write $M(x)$ for the element
of $R$ obtained by substituting $x_w$ for $X_w$, and $M(\bar x)$ for its image in
$\bar R$. Let $(X)=(X_w:w\in W)$ denote the maximal ideal of $B$.

 \vskip 1mm
 \noindent
\textsc{Step 1.} The homomorphism $B_{(X)}\to\bar R$, $X_w\mapsto\bar x_w$, is faithfully
flat. Indeed, it is a local homomorphism of Noetherian local rings, $\bar R/(\bar x)\bar R$
is a field, and $\operatorname{Tor}_1^B(B/(X),\bar R)$ is the first Koszul homology of the
sequence $(\bar x_w)$ on $\bar R$, which vanishes because $(\bar x_w)$ is a regular sequence
by Theorem \ref{thm:monomial}(1); so the local criterion of
flatness applies \cite[Theorem 22.3]{Mat}, and a flat local homomorphism is faithfully flat. Consequently, for a monomial $M$ and a monomial
ideal $\fa$ of $B$,
\begin{equation}\label{eq:ffl}
M(\bar x)\in\fa\bar R\iff M\in\fa ,
\end{equation}
because $\fa\bar R\cap B_{(X)}=\fa B_{(X)}$ and all associated primes of the monomial
ideal $\fa$ are contained in $(X)$.

\vskip 1mm
 \noindent
\textsc{Step 2.} For a minimal vertex cover $C$ of $H_W$ put
$\q_C=\mathfrak g+(x_w : w\in C)R$. This is a prime ideal generated by part of a regular
system of parameters, so its powers are $\q_C$-primary. By Theorem \ref{thm:monomial}(2),
$J_GR=\mathfrak g+I(H_W)(x)R$. Since $I(H_W)=\bigcap_C\p_C$ and $B_{(X)}\to\bar R$ is flat,
$J_GR=\bigcap_C\q_C$; so the $\q_C$ are the minimal primes of $J_GR$, and
$J_GR_{\q_C}=\q_CR_{\q_C}$. Symbolic powers commute with localization, hence
\[
J_G^{(s)}R=(J_GR)^{(s)}=\bigcap_C\q_C^s .
\]

\vskip 1mm
 \noindent
\textsc{Step 3.} Suppose that $I(H_W)^{(s)}\not\subseteq I(H_W)^r$. Both ideals are monomial
ideals, so there is a monomial $M\in I(H_W)^{(s)}\setminus I(H_W)^r$. As
$M\in\p_C^s$ for every minimal vertex cover $C$, we get $M(x)\in\q_C^s$ for all $C$, that
is, $M(x)\in J_G^{(s)}R$ by Step 2. If $M(x)$ were in $J_G^rR$, then passing to $\bar R$
we would get $M(\bar x)\in I(H_W)^r\bar R$, hence $M\in I(H_W)^r$ by \eqref{eq:ffl}, a
contradiction. So $J_G^{(s)}R\not\subseteq J_G^rR$, and therefore
$J_G^{(s)}\not\subseteq J_G^r$. The statement on the resurgence follows from its
definition. This proves (1).

(2) Let $w_1,\dots,w_{2k+1}$ be the vertices of an odd cycle of $H_W$, in cyclic order,
and for $s\ge k+1$ put
\[
M=X_{w_1}X_{w_2}\cdots X_{w_{2k+1}}(X_{w_1}X_{w_2})^{s-k-1} .
\]
Every vertex cover $C$ of $H_W$ contains at least $k+1$ vertices of the cycle and at
least one of $w_1,w_2$. So $M\in\p_C^s$ for every $C$, that
is, $M\in I(H_W)^{(s)}$. On the other hand $M$ has degree $2s-1$, while $I(H_W)^s$ is
generated in degree $2s$. Now apply (1) with $r=s$.
\end{proof}

For $s=k+1$ the monomial $M$ in the proof of (2) is the product of the variables of the odd
cycle, the classical element of $I(C_{2k+1})^{(k+1)}\setminus I(C_{2k+1})^{k+1}$ of
\cite{SVV}; Theorem \ref{thm:containment}(1) transports exactly this obstruction to $J_G$.
Note that Theorem \ref{thm:containment} gives obstructions only: a containment
$I(H_W)^{(s)}\subseteq I(H_W)^r$ carries no information about $J_G^{(s)}\subseteq J_G^r$,
since $J_G$ may have further minimal primes not contained in $P_W(G)$.

\begin{corollary}\label{cor:whisker}
Let $H$ be a graph and $G$ a graph containing $H^*$ as an induced subgraph.
\begin{enumerate}
\item If $I(H)^{(s)}\not\subseteq I(H)^r$, then $J_G^{(s)}\not\subseteq J_G^r$. In
particular $\rho(J_G)\ge\rho(J_{H^*})\ge\rho(I(H))$.
\item If $H$ contains an odd cycle of length $2k+1$, then $J_G^{(s)}\ne J_G^s$ for all
$s\ge k+1$.
\item If $H$ is a cycle of length $2k+1\ge5$, then $H^*$ is a net-free graph on $4k+2$
vertices with $J_{H^*}^{(s)}\ne J_{H^*}^s$ for all $s\ge k+1$.
\item If $H=K_m$ with $m\ge3$, then $\rho(J_{H^*})\ge2(m-1)/m$. Consequently, for every
real number $c<2$ there are a graph $G$ and integers $s\ge cr$ with
$J_G^{(s)}\not\subseteq J_G^r$.
\end{enumerate}
\end{corollary}

\begin{proof}
In $H^*$ the set $W=V(H)$ is anchored: the only neighbour of $w$ outside $W$ is $u_w$, and
$H^*-W$ consists of the isolated vertices $u_w$. So $C_w=\{u_w\}\ne C_{w'}$ for
$w\ne w'$, and the contact graph is $H$ itself. By Theorem \ref{thm:containment},
statements (1) and (2) hold for $G=H^*$. By Lemma \ref{lem:induced},
$J_{H^*}^{(s)}=J_G^{(s)}\cap S_{H^*}$ and $J_{H^*}^r=J_G^r\cap S_{H^*}$; so
$J_G^{(s)}\subseteq J_G^r$ implies $J_{H^*}^{(s)}\subseteq J_{H^*}^r$, and (1) and (2)
follow for $G$.

(3) A whisker graph of a cycle of length at least $4$ contains no triangle, hence no net.
Apply (2).

(4) The minimal vertex covers of $K_m$ are the sets of $m-1$ vertices. Hence for $t\ge1$
the monomial $(X_1\cdots X_m)^t$ lies in $I(K_m)^{(t(m-1))}$. Its degree is $tm$, so it
does not lie in $I(K_m)^r$ for $r=\lfloor tm/2\rfloor+1$. Thus
\[
\rho(I(K_m))\ge\sup_{t\ge1}\frac{t(m-1)}{\lfloor tm/2\rfloor+1}=\frac{2(m-1)}m ,
\]
the supremum being the limit for $t\to\infty$. (In fact $\rho(I(K_m))=2(m-1)/m$ by \cite[Theorem 4.3]{CM}, but the lower bound suffices here.)
 Now apply (1), and let $m\to\infty$.
\end{proof}

The whisker construction of Corollary \ref{cor:whisker} is, in the following sense, the
inverse of the passage from a graph to its contact graphs.

\begin{proposition}\label{prop:clique}
Let $W$ be an anchored set of $G$ and let $W'\subseteq W$ be a set of vertices for which
the components $C_w$, $w\in W'$, of $G-W$ are pairwise distinct; choose for each
$w\in W'$ a neighbour $u_w\in C_w$ of $w$ and put $H'=H_W[W']$. Then $H'$ is the induced
subgraph of $G$ on $W'$, and the induced subgraph of $G$ on $W'\cup\{u_w : w\in W'\}$ is
the whisker graph $(H')^*$. In particular, if $H_W$ contains a clique on $m$ vertices,
then $G$ contains $K_m^*$ as an induced subgraph.
\end{proposition}

\begin{proof}
An edge of $G$ with both ends in $W'$ is an edge of $H_W$, because the components $C_w$,
$w\in W'$, are pairwise distinct; so $H'$ is the induced subgraph of $G$ on $W'$. Let
$w\ne w'$ in $W'$. Every neighbour of $w'$ outside $W$ lies in $C_{w'}$, whereas
$u_w\in C_w\ne C_{w'}$; hence $u_w$ is not adjacent to $w'$. Nor are $u_w$ and $u_{w'}$
adjacent, lying in different components of $G-W$. As $u_w$ is adjacent to $w$, the induced
subgraph of $G$ on $W'\cup\{u_w : w\in W'\}$ is $(H')^*$. Finally, the vertices of a
clique of $H_W$ have pairwise distinct components and span a complete graph, so they may
be taken as $W'$.
\end{proof}

Together with Corollary \ref{cor:whisker} this bounds the resurgence of $J_G$ from below
for an arbitrary graph $G$, in terms of two invariants of a contact graph.

\begin{corollary}\label{cor:resurgence}
Let $W$, $W'$ and $H'$ be as in Proposition \ref{prop:clique}, with $|W'|=m$ and
$\tau=\tau(H')$. Then
\[
\rho(J_G)\ \ge\ \rho(I(H'))\ \ge\ \frac{2\tau}{m} .
\]
In particular, if the contact graph $H_W$ has clique number $\omega\ge3$, then
$\rho(J_G)\ge2(\omega-1)/\omega$; and $\rho(J_G)\ge4/3$ for every graph $G$ containing
an induced net.
\end{corollary}

\begin{proof}
By Proposition \ref{prop:clique} the graph $G$ contains $(H')^*$ as an induced subgraph,
so $\rho(J_G)\ge\rho(I(H'))$ by Corollary \ref{cor:whisker}(1). For the second
inequality, let $t\ge1$ and put $M=\bigl(\prod_{w\in W'}X_w\bigr)^t$. Every minimal
vertex cover $C$ of $H'$ satisfies $|C|\ge\tau$, so $M\in\p_C^{t\tau}$ and therefore
$M\in I(H')^{(t\tau)}$. As $M$ has degree $tm$ and $I(H')^r$ is generated in degree $2r$,
$M\notin I(H')^r$ for $r=\lfloor tm/2\rfloor+1$. Hence
\[
\rho(I(H'))\ \ge\ \sup_{t\ge1}\frac{t\tau}{\lfloor tm/2\rfloor+1}=\frac{2\tau}m ,
\]
the supremum being the limit for $t\to\infty$. A clique on $\omega$ vertices has
$\tau=\omega-1$ and $m=\omega$, and the net is the case $\omega=3$.
\end{proof}

For $H'=K_m$ the second inequality is the computation of Corollary \ref{cor:whisker}(4).
The bound $2\tau/m$ is non-trivial exactly when $\tau>m/2$, which by K\H{o}nig's theorem
fails for every bipartite $H'$, in accordance with \cite{SVV}.

\begin{remark}\label{rem:monomial}
(a) \emph{The net.} The net is the whisker graph of the triangle. So Corollary
\ref{cor:whisker}(2) with $k=1$ gives a proof of Corollary \ref{cor:net} which does not
use \cite{ERT}, and Corollary \ref{cor:resurgence} with $\omega=3$ gives
$\rho(J_G)\ge4/3$ for every graph $G$ containing an induced net. Conversely, by
Proposition \ref{prop:clique} with $m=3$, a triangle in a contact graph of $G$ forces an
induced net in $G$. So nets in $G$ and triangles in the contact graphs of $G$ detect each
other.

(b) \emph{Net-free graphs.} Corollary \ref{cor:whisker}(3) answers \cite[Question 5.6]{ERT} in the negative. More generally, the whisker graph of the
cycle of length $2k+1$ is a forbidden induced subgraph for the equality
$J_G^{(s)}=J_G^s$ for every $s\ge k+1$, and no two of these graphs contain each other as
induced subgraphs, since the only cycle of $C_{2k+1}^*$ has length $2k+1$. For $k\ge2$ Theorem \ref{thm:containment}(2) says nothing about the powers $s\le k$, and by the remark following Theorem \ref{thm:containment} it cannot: it yields obstructions only. For the whisker graph $G=C_5^*$ of the $5$-cycle, a net-free graph on $10$ vertices, a computation with \textsc{Macaulay2} \cite{M2} over $\mathbb Q$, using \eqref{eq:symbolicbei} with the $21$ minimal primes of $J_G$ (the cut sets of $C_5^*$ are the subsets of the cycle containing no three consecutive vertices), shows that
\[
J_G^{(2)}=J_G^2,~\text{whereas}~ J_G^{(3)}\ne J_G^3
\]
by Corollary \ref{cor:whisker}(3). Thus the implication (c)$\Rightarrow$(a) of \cite[Question 5.6]{ERT} fails: the equality of ordinary and symbolic powers for the second power does not propagate to higher powers, in contrast to the situation for almost complete intersections (Corollary \ref{cor:aci}), for closed graphs \cite{EH} and for the graphs of \cite[Theorem 4.1]{ERT}. The equivalence (c)$\Leftrightarrow$(d) of \cite[Question 5.6]{ERT}, verified there for graphs with at most $8$ vertices, is not contradicted by this example, and we do not know whether it holds in general. It would be interesting to know, for the whisker graph of $C_{2k+1}$, whether $J^{(s)}=J^s$ for all $s\le k$, as is the case for the edge ideal $I(C_{2k+1})$ \cite{SVV}; Theorem \ref{thm:containment}(2) shows that the equality fails exactly from $s=k+1$ on if this is the case.

(c) \emph{Consistency with the positive results.} See Proposition
\ref{prop:contactforest} and Corollaries \ref{cor:noobstruction} and
\ref{cor:closedbipartite} below: for every graph treated in Theorems \ref{thm:forest} and
\ref{thm:Fe}, for every graph of Theorem \ref{thmC}, and for every closed graph, all
contact graphs are bipartite, so Theorem \ref{thm:containment} gives no obstruction there,
as it must be.

(d) \emph{Edge ideals.} For monomial edge ideals $I(H)^{(s)}=I(H)^s$ for all $s$ if and
only if $H$ is bipartite \cite{SVV}; for the resurgence of edge ideals of non-bipartite
graphs see \cite{CM,JKM}. Theorem \ref{thm:containment} shows that the
bipartiteness of all contact graphs is necessary for $J_G^{(s)}=J_G^s$ for all $s$.

(e) \emph{$F$-purity.} Three pairwise non-adjacent vertices of a graph form an
\emph{asteroidal triple} if any two of them are joined by a path avoiding the closed
neighbourhood of the third. Let $H$ be a $2$-connected graph on at least three vertices,
and let $u_1,u_2,u_3$ be the pendant vertices of $H^*$ attached at three distinct vertices
$w_1,w_2,w_3$ of $H$. They are pairwise non-adjacent, and for $\{i,j,l\}=\{1,2,3\}$ the
graph $H-w_l$ is connected, so $u_i$ and $u_j$ are joined in $H^*$ by a path avoiding
$N[u_l]=\{u_l,w_l\}$. Hence $u_1,u_2,u_3$ form an asteroidal triple, and $S/J_{H^*}$ is
not $F$-pure in any positive characteristic \cite[Theorem~B]{LM}.
 This applies to the graphs of
Corollary \ref{cor:whisker}(3) and (4): for them the containment of \cite{GH} is not
available, so the obstruction of Theorem \ref{thm:containment} is not subsumed by
$F$-purity.
\end{remark}

For the graphs treated in the previous sections the necessary condition of (d) holds for a reason that is visible on the graph alone.

\begin{proposition}\label{prop:contactforest}
Let $G$ be a graph with at most two vertices of degree at least $3$. Then the contact graph
$H_W$ of every anchored set $W$ of $G$ is a forest.
\end{proposition}

\begin{proof}
The graph $H_W$ is a subgraph of the induced subgraph of $G$ on $W$. Suppose that $H_W$
contained a cycle $C$. Then $C$ is a cycle of $G$ and $V(C)\subseteq W$, so $C$ has at least
three vertices. Each $w\in V(C)$ has its two neighbours on $C$ inside $W$ and, $W$ being
anchored, a further neighbour outside $W$; hence $\deg_G(w)\ge3$. So $G$ has at least three
vertices of degree at least $3$, a contradiction.
\end{proof}

\begin{corollary}\label{cor:noobstruction}
Let $G$ be a graph such that either $G-e$ is a linear forest for some edge $e$, or the edge
binomials of $G$ form a $d$-sequence in some order. Then every contact graph of $G$ is a
forest; in particular Theorem \ref{thm:containment} yields no obstruction to
$J_G^{(s)}=J_G^s$.
\end{corollary}

\begin{proof}
In the first case every vertex other than the two ends of $e$ has degree at most $2$ in
$G$. In the second, by Theorem \ref{thm:components} at most one component of $G$ is not a
path, and by Corollary \ref{cor:bicyclic} that component has at most two vertices of degree
at least $3$. Apply Proposition \ref{prop:contactforest}.
\end{proof}

For closed graphs we do not know a direct argument, but the equality of symbolic and
ordinary powers forces the conclusion:

\begin{corollary}\label{cor:closedbipartite}
If $G$ is a closed graph, then every contact graph of $G$ is bipartite.
\end{corollary}

\begin{proof}
If some $H_W$ contained an odd cycle of length $2k+1$, then $J_G^{(s)}\ne J_G^s$ for all
$s\ge k+1$ by Theorem \ref{thm:containment}(2), contradicting \cite[Corollary 3.4]{EH}.
\end{proof}

It would be of interest to have a combinatorial proof of Corollary
\ref{cor:closedbipartite}, and to know whether the necessary condition of Remark
\ref{rem:monomial}(d) is also sufficient. The condition is satisfied by every class for
which the equality $J_G^{(s)}=J_G^s$ is known (Remark \ref{rem:monomial}(c)) and it is
violated by every graph for which the equality is known to fail (the net, and the whisker
graphs of odd cycles). A systematic computational test of its sufficiency on small graphs,
for instance on the graphs with at most $8$ vertices for which \cite{ERT} verified
(c)$\Leftrightarrow$(d) of \cite[Question 5.6]{ERT}, would be a natural next step; we have not
carried it out.

\appendix
\section{Proof of Lemma \ref{lem:crossing}}\label{app:crossing}

We keep the notation introduced before Lemma \ref{lem:chord}: $G$ is a connected graph with
a $d$-ordering $e_1,\dots,e_m$, $F=G_{k_0-1}$ is the last linear forest in the ordering,
$e=e_{k_0}=\{i,j\}$ is crossing with an interior end $i$, and $X=\{e_l : l>k_0\}$.

\begin{proof}[Proof of Lemma \ref{lem:crossing}]
By Theorem \ref{thm:firststep}(A) every edge of $X$ contains $i$. So the edges of $G$
outside $F$ are $iw_1,\dots,iw_r$, in the order of the $d$-ordering, with $w_1=j$. In
particular $G-i=F-i$ is a linear forest; its components are the branches at $i$. Put
$H_l=F+\{iw_1,\dots,iw_{l-1}\}$. For a branch $Y$ let $A_l(Y)$ be the set of neighbours of
$i$ in $Y$ in the graph $H_l$; $Y$ is \emph{attached at time $l$} if
$A_l(Y)\ne\emptyset$.

If $i\in T$ then $G-T=H_l-T$. So admissibility of $iw_l$ for $(H_l,G)$ reads:
\begin{itemize}
\item[$(\star)$] for every $T\in\cC(H_l)$ with $i\notin T$: if $w_l\in T$ or $w_l\sim i$
in $H_l-T$, then for every $s>l$, $w_s\in T$ or $w_s\sim i$ in $H_l-T$.
\end{itemize}
Consider the hypothesis
\begin{itemize}
\item[$(\mathrm{Hyp}_l)$] every branch attached at time $l$ has exactly one neighbour of
$i$ in $H_l$, and it is an end of the branch.
\end{itemize}
$(\mathrm{Hyp}_1)$ holds: the attached branches are the two pieces of the path of $F$
through $i$, each joined to $i$ at its end.

\smallskip\noindent\textsc{Claim 1.} Let $l<r$ and assume $(\mathrm{Hyp}_l)$. If the branch
$Z$ of $w_l$ is unattached at time $l$, then $w_l$ is an end of $Z$; consequently
$(\mathrm{Hyp}_{l+1})$ holds.

Suppose $w_l$ is an interior vertex of $Z$. Then $\{w_l\}$ is a cut set of $H_l$. Take
$s>l$ and let $Y$ be the branch of $w_s$. If $Y$ is unattached at time $l$, put
$T=\{w_l\}$. If $Y$ is attached, write $Y=y_1,\dots,y_q$ with $A_l(Y)=\{y_1\}$ and
$w_s=y_u$, $u\ge2$, and put $T=\{w_l,y_{u-1}\}$; the vertex $y_{u-1}$ separates $y_u$ from
$i$, so $T\in\cC(H_l)$. In both cases $w_l\in T$, while $w_s\notin T$ and $w_s$ is not
connected to $i$ in $H_l-T$. This violates $(\star)$.

\smallskip\noindent\textsc{Claim 2.} Let $l<r$ and assume $(\mathrm{Hyp}_l)$. If the branch
$Z=z_1,\dots,z_p$ of $w_l$ is attached at time $l$, with $A_l(Z)=\{z_1\}$, then $l=r-1$,
$w_l=z_p$, and $w_r=z_u$ with $2\le u\le p-1$.

Let $s>l$ and let $Y$ be the branch of $w_s$. If $Y$ is unattached at time $l$, take
$T=\emptyset$: then $w_l\sim i$ but $w_s\not\sim i$, violating $(\star)$. If $Y$ is
attached and $Y\ne Z$, write $w_s=y_u$ as above and take $T=\{y_{u-1}\}$: then
$w_l\sim i$ in $H_l-T$ while $w_s$ is cut off, violating $(\star)$. So $Y=Z$. Write
$w_l=z_\nu$, $w_s=z_u$ with $\nu,u\ge2$, $\nu\ne u$. Take $T=\{z_{u-1}\}\in\cC(H_l)$. In
$H_l-T$ the vertices of $Z$ not connected to $i$ are exactly $z_u,\dots,z_p$. Since
$w_s\notin T$ and $w_s\not\sim i$, the contrapositive of $(\star)$ gives $w_l\notin T$ and
$w_l\not\sim i$, so $\nu>u$. If $\nu<p$ then
$T'=\{z_{u-1},z_\nu\}\in\cC(H_l)$: $z_\nu$ is an interior vertex of the path
$z_u,\dots,z_p$, and $z_{u-1}$ separates $z_u$ from $i$. Then $w_l\in T'$ while $w_s$ is
cut off from $i$, violating $(\star)$. Hence $w_l=z_p$, and every later $w_s$ equals some
$z_u$ with $2\le u\le p-1$.

It remains to show $l+1=r$. Suppose $l+1<r$. In $H_{l+1}$ the neighbours of $i$ in $Z$ are
$z_1$ and $z_p$. Write $w_r=z_u$ and take $T=\{z_{u-1},z_{u+1}\}$. In
$H_{l+1}-z_{u+1}$ the vertex $z_u$ hangs from $z_{u-1}$, which is still connected to $i$
through $z_1$; symmetrically for $z_{u+1}$ and $z_p$. So $T\in\cC(H_{l+1})$ and $z_u$ is
isolated in $H_{l+1}-T$. The vertex $w_{l+1}$ is another vertex of $Z$: either it lies in
$T$, or it lies on a segment containing $z_1$ or $z_p$ and so is connected to $i$. In both
cases $(\star)$ for the step $l+1$ is violated. This proves Claim 2.

 By Claims 1 and 2 and induction, for every
$l\le r-2$ the vertex $w_l$ is an end of a branch unattached at time $l$, and
$(\mathrm{Hyp}_{r-1})$ holds if $r\ge2$. For the last two steps there are two
possibilities.

(a) $r=1$, or $w_{r-1}$ is an end of an unattached branch. Then $(\mathrm{Hyp}_r)$ holds.
Since $G$ is connected, at most one branch is unattached at time $r$, and it contains
$w_r$. If $w_r$ lies in an unattached branch, that branch becomes simple or of type I. If
$w_r$ lies in an attached branch, that branch acquires a second neighbour of $i$ besides
one of its ends, so it is of type II. All other branches are simple.

(b) $r\ge2$ and the branch $Z$ of $w_{r-1}$ is attached at time $r-1$. By Claim 2 the
neighbours of $i$ in $Z$ are $z_1$, $z_p$ and one $z_u$ with $2\le u\le p-1$, so $Z$ is of
type III. All branches are attached at time $r-1$ because $w_r\in Z$; so the others are
simple.

In all cases $G\in\cD$ with $v=i$.
\end{proof}

\subsection*{Acknowledgments.}
The First author is supported by Scientific and Technological Research Council of Turkey T\"UB\.{I}TAK under the Grant 124F113. He is thankful to T\"UB\.{I}TAK for their support.
 The second author gained valuable insights into several topics related to this paper during ``Recent Trends in Commutative Algebra 2026: A Platinum Jubilee Conference'', held at IIT Kharagpur. The second author is grateful to the organizers for providing a stimulating academic environment and opportunities for fruitful discussions. The second author also acknowledges partial financial support from the National Board for Higher Mathematics (NBHM) and the Science and Engineering Research Board (SERB).

\subsection*{Data availability statement.}
Data sharing is not applicable to this article, as no datasets
were generated or analyzed during the current study.

\subsection*{Conflict of interest.}
The authors declare that there are no competing interests
that could have influenced the work reported in this paper.

\subsection*{Declaration of AI Use}
OpenAI's ChatGPT was used as a writing assistance tool during the
preparation of this manuscript, primarily for language refinement
and cross-checking references.


\end{document}